\documentclass[pdflatex,sn-mathphys-num]{sn-jnl}

\usepackage{graphicx}%
\usepackage{multirow}%
\usepackage{amsmath,amssymb,amsfonts}%
\usepackage{amsthm}%
\usepackage{mathrsfs}%
\usepackage[title]{appendix}%
\usepackage{xcolor}%
\usepackage{textcomp}%
\usepackage{manyfoot}%
\usepackage{booktabs}%
\usepackage{algorithm}%
\usepackage{algorithmicx}%
\usepackage{algpseudocode}%
\usepackage{listings}%
\usepackage{epstopdf}
\usepackage{cases}
\usepackage{subcaption}
\usepackage{setspace}
\usepackage{tabularx}

\theoremstyle{thmstyleone}%
\newtheorem{theorem}{Theorem}
\newtheorem{lemma}{Lemma}
\newtheorem{assumption}{Assumption}

\theoremstyle{thmstyletwo}%
\newtheorem{remark}{Remark}%

\theoremstyle{thmstylethree}%
\newtheorem{definition}{Definition}%

\begin{document}

	\title{An adaptive inertial proximal ADMM for nonconvex composite optimization}

	
	\author[1]{\fnm{Jiachen} \sur{Jin}}\email{jinjiachen@nudt.edu.cn}
	
	\author[1]{\fnm{Kangkang} \sur{Deng}}\email{freedeng1208@gmail.com}
	
	\author*[1]{\fnm{Hongxia} \sur{Wang}}\email{wanghongxia@nudt.edu.cn}
	
	\affil[1]{\orgdiv{College of Science}, \orgname{National University of Defense Technology}, \city{Changsha}, \postcode{410073}, \state{Hunan}, \country{China}}
	
	
	\abstract{
		This paper considers nonconvex composite optimization problems, where the objective is the sum of two proper lower semicontinuous functions. While the inertial proximal alternating direction method of multipliers (ADMM) has been extensively studied in the convex setting, its nonconvex counterpart is less developed. Existing nonconvex inertial ADMM methods typically only apply extrapolation to the primal variables, and their convergence guarantees often rely on smoothness assumptions. We propose an adaptive inertial proximal ADMM (AIP-ADMM) that applies inertial extrapolation to both the primal and dual variables. This method updates the multiplier in a discounted manner and incorporates projections. The nonexpansiveness of the projections allows the dual difference to be bounded under minimal continuity assumptions. We introduce a trajectory-driven momentum mechanism into the dual update to amplify favorable momentum for acceleration and invert unfavorable momentum for alignment with the gradient. We prove that the AIP-ADMM algorithm converges to an $\epsilon$-stationary solution in $\mathcal{O}(\epsilon^{-3})$ iterations. Numerical experiments on sparse quantile regression and phase retrieval demonstrate the effectiveness of our proposed method. To our knowledge, this is the first nonconvex ADMM-based method that explicitly attempts dual extrapolation with a theoretical guarantee.

		}

	
	
	
	\maketitle
	
	\section{Introduction}\label{sec1}
	This work considers nonconvex composite optimization of the form
	\begin{equation}\label{op}
		\min_x f(x)+g(Ax),
	\end{equation}
	where $f$ and $g$ are proper and lower semicontinuous functions on $\mathbb{R}^n$ and $\mathbb{R}^m$, respectively, and $A\in \mathbb{R}^{m\times n}$. Problems of this type arise in many applications throughout the data and imaging sciences  \cite{boyd2011distributed,chang2019blind,fan2001variable,ma2024untrained,wen2012alternating}. 
	
	One important instance is phase retrieval \cite{fannjiang2020numerics,jaganathan2016phase}, which aims to recover an unknown signal $x\in\mathbb{R}^n$ from its magnitude $b\in\mathbb{R}^m$. This is a challenging inverse problem because phase information is lacking. To overcome the ill-posedness of phase retrieval, a robust formulation can be stated as follows:
	\begin{equation}\label{eq:RPR}
		\min_x \frac{1}{2 m}\||A x|-b\|^2+P(x),
	\end{equation}
	where $|\cdot|$ denotes the magnitude of (possibly complex-valued) linear measurements $A$, and $P(x):\mathbb{R}^n\to \mathbb{R}$ is a regularization term. The $\ell_1$-norm is a popular sparse penalty, but it leads to estimation bias. Smoothly clipped absolute deviation (SCAD) \cite{fan2001variable} and minimax concave penalty (MCP) \cite{zhang2010nearly}, both of which are nonconvex and nonsmooth, can provide sparsity with low bias. Phase retrieval has been widely used in many research fields, such as X-ray crystallography \cite{miao1999extending}, quantum tomography \cite{kech2015quantum}, and optics \cite{shechtman2015phase}.
	The alternating direction method of multipliers (ADMM) is a powerful algorithm that exploits the separable block structure of (\ref{eq:RPR}). However, since robust phase retrieval with nonconvex nonsmooth regularization lacks Lipschitz smoothness, it is unclear whether existing nonconvex ADMM methods \cite{bai2025inexact,bolte2014proximal,Bot2020proximal,Li2015GLOBAL,yang2022proximal,zhou2026perturbed} can reach a stationary point.
	
	Despite its effectiveness, ADMM may converge slowly in practice, particularly for large-scale problems. 
	To improve numerical performance, recent studies \cite{hien2024inertial,hien2022inertial,huynh2026heavy} have incorporated inertial extrapolation, originating from the heavy-ball method \cite{polyak1964some}, into ADMM. At each iteration, ADMM is applied to a point extrapolated from the current iterate along the direction of the previous movement. However, in nonconvex settings, the converged inertial ADMM updates only the primal variable via extrapolation. In contrast, in convex optimization, inertial ADMM explicitly includes extrapolation for all variables \cite{chen2015inertial}. Since both primal and dual updates are equally important within the primal-dual framework, we propose a nonconvex inertial ADMM algorithm with extrapolation for both the primal and dual variables, and prove its convergence without requiring smoothness assumptions.

	\subsection{Related works}
	ADMM has been widely successful in solving convex optimization problems of the form (\ref{op}) \cite{boyd2011distributed,Chen2021On,he20121,sun2025accelerating}. However, establishing convergence guarantees becomes more challenging when one or both functions are nonconvex. Existing results typically assume that at least one component of the objective function is smooth \cite{bai2025inexact,Bot2020proximal,Li2015GLOBAL}. Several studies \cite{li2025riemannian,Mirzaeifard2025Smoothing,yuan2025admm} have explored smoothing mechanisms that modify the intrinsic nonsmooth geometry of a block to obtain the required smoothness, instead of imposing the smoothness assumption directly. Theoretically, these smoothness or smoothing conditions are essential for bounding the dual ascent difference, which typically appears as a nonnegative term in the merit function, by the primal descent difference, thereby guaranteeing merit descent. Some applications \cite{liu2023entropy,wen2012alternating} assume the summability of the dual difference directly; however, this assumption is far from satisfactory. Recently, Barber and Sidky \cite{barber2024convergence} showed that convergence can be achieved under a restricted strong convexity assumption, circumventing the need for smoothness or differentiability of either block. However, this structural condition is difficult to verify in practice. Thus, a general convergence theory for nonconvex ADMM that covers the fully nonsmooth regime without additional regularity remains elusive.
	
	The inertial proximal ADMM in the convex setting was systematically studied by Chen et al. \cite{chen2015inertial}, who proposed a class of inertial proximal ADMMs unifying the inertial proximal point method and the proximal ADMM for linearly constrained convex optimization. Under mild assumptions, they established convergence, as well as asymptotic $o(1/\sqrt{k})$ and nonasymptotic $\mathcal{O}(1/\sqrt{k})$ rates. Huynh and Hwang \cite{huynh2026heavy} proposed a family of ADMM variants that incorporate heavy-ball momentum into the dual-variable updates. Under local strong concavity and Lipschitz continuity assumptions, they proved the local linear convergence of the dual iterates. These results demonstrate that inertial extrapolation on both the primal and dual variables is algorithmically meaningful and analyzable in the convex setting.
	In contrast, the nonconvex counterpart remains less explored. Hien et al. \cite{hien2022inertial} proposed an inertial ADMM framework (iADMM) for nonconvex nonsmooth multiblock composite optimization, updating each block using the majorization-minimization principle. They proved subsequential convergence and, under the Kurdyka-Lojasiewicz (KL) property \cite{attouch2013convergence,bolte2014proximal}, global convergence. A key feature of iADMM is that the inertial term is attached to the primal block updates while the dual update is performed noninertially. This structural choice has appeared in subsequent variants \cite{dang2025multi,hien2024inertial,wang2026inertial}.
	The work most similar to ours is the inertial nonconvex alternating minimization framework of Sun et al. \cite{sun2019inertial} for image deblurring, in which inertial extrapolation is applied to both the primal and dual variables.
	However, the dual extrapolation in this method is not theoretically warranted, and a convergence guarantee for a genuinely dual-inertial nonconvex ADMM remains unestablished.

	\subsection{Contributions}
	In this paper, we propose an adaptive inertial proximal ADMM (AIP-ADMM) to solve problem (\ref{op}). 
	Our contributions are summarized as follows:
	\begin{itemize}
		\item The AIP-ADMM algorithm updates the multiplier using a projection step. The nonexpansiveness of the Euclidean projection allows us to bound the dual difference with minimal continuity assumptions, eliminating the need for difficult-to-verify structural conditions. Unlike other nonconvex methods, which rely on the KL condition for convergence, our work shows that the AIP-ADMM algorithm converges to an $\epsilon$-stationary solution in $\mathcal{O}(\epsilon^{-3})$ iterations. A comparison with existing inertial ADMM methods is provided in Table \ref{tab:comparison-admm}. 
		
		\item The AIP-ADMM algorithm incorporates inertial extrapolation for both the primal and dual variables. We introduce an adaptive momentum mechanism into the dual update. Favorable momentum is amplified for acceleration, whereas unfavorable momentum is reversed to align with the gradient. This alignment policy improves convergence adaptability in nonconvex settings by using geometric information to guide the update trajectory. To the best of our knowledge, AIP-ADMM is the first nonconvex ADMM-based method to explicitly attempt dual extrapolation with theoretical guarantees. Numerical experiments on sparse quantile regression and phase retrieval demonstrate the effectiveness of the AIP-ADMM algorithm. 
		
	\end{itemize}
	
	\begin{table}[h]
		\caption{A comparison of inertial ADMM methods for problem (\ref{op}), where ``---'' indicates that the corresponding feature is not present or that the complexity has not been specified. All of the nonconvex work \cite{hien2024inertial,hien2022inertial,sun2019inertial,wang2026inertial} analyzes convergence with an additional KL condition. Furthermore, the type of the convergence rate depends on the value of the KL exponent.}
		\label{tab:comparison-admm}
		\centering	
		\begin{tabular}{cccc}
			\hline
			\textbf{Methods} & \textbf{Settings} & \textbf{Inertia} & \textbf{Complexity} \\
			\hline
			\cite{chen2015inertial} & $f$ and $g$: convex & Both & $\mathcal{O}(\epsilon^{-2})$\\
			\cite{huynh2026heavy} & $f$: smooth and strongly convex, $g$: convex & Dual & $\mathcal{O}\big(\log(1/\epsilon)\big)$\\ 
			\hline
			\cite{hien2024inertial} & $f$: smooth, $g$: Lipschitz smooth & Primal & --- \\
			\cite{hien2022inertial} & $g$: Lipschitz smooth & Primal & --- \\
			\cite{wang2026inertial} & $g$: Lipschitz smooth & Primal & --- \\
			\cite{sun2019inertial}\footnotemark & $g$: Lipschitz smooth & Both & --- \\
			{\bf Ours} & $g$: Lipschitz continuous & Both & $\mathcal{O}(\epsilon^{-3})$ \\
			\hline
		\end{tabular}
	\end{table}
	\footnotetext[1]{We would like to point out that the second equality of expression (51) is incorrect in the proof. Therefore, its dual extrapolation is unwarranted.}
	
	\subsection{Notation and organization}
	The inner product and the \(\ell_2\)-norm are denoted by \(\langle \cdot,\cdot \rangle\) and \(\|\cdot\|\), respectively. The superscript \(\top\) denotes the matrix/vector transpose operator. \(I_n\) is the identity matrix of size \(n\)-by-\(n\). \(H\succ 0\) denotes that the matrix \(H\) is symmetric and positive definite. For any \(H\succ 0\) of size \(n\)-by-\(n\) and vectors \(x,y\in \mathbb{R}^n\), we define \(\langle x,y \rangle_H=x^\top H y\) and \(\|x\|^2_H=x^\top H x\). Then, for any \(H\succ 0\), we have \(\sigma_{\min} (H) \|x\|^2\leq \|x\|^2_H \leq \sigma_{\max} (H) \|x\|^2\), where \(\sigma_{\min} (H)\) and \(\sigma_{\max} (H)\) denote the smallest and largest eigenvalues of \(H\), respectively. The distance from \(x\) to set \(\mathcal{C}\) is denoted by \({\rm dist}(x,\mathcal{C})=\min_{y\in\mathcal{C}}\|x-y\|\). We define \(\mathbb{B}_\Lambda:=\{\|\lambda\|\leq\Lambda\}\), and \(\Pi_{\mathbb{B}_\Lambda}\) denotes the Euclidean projection onto \(\mathbb{B}_\Lambda\). \({\rm sign}(\cdot)\) is the sign function.

	The outline of this paper is as follows: In Sections \ref{sec2} and \ref{sec3}, we describe the AIP-ADMM framework and study its convergence, respectively. Section \ref{sec4} presents numerical results demonstrating the effectiveness of AIP-ADMM. Section \ref{sec5} concludes the paper.
	
	\begin{figure}[]
		\centering
		\begin{subfigure}{.45\linewidth}
			\centering
			\includegraphics[width=\linewidth]{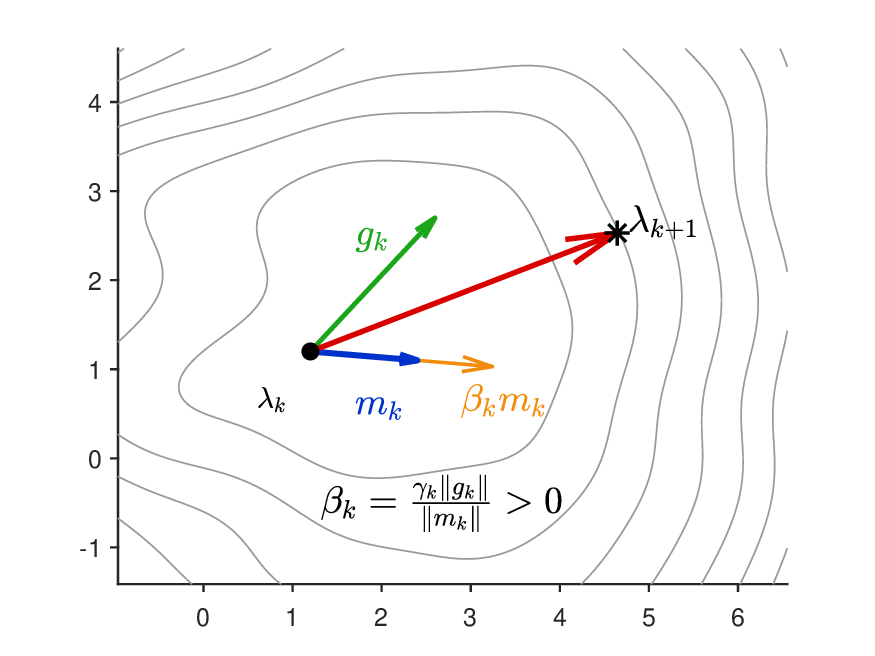}
			\caption{Trustworthy momentum.}
		\end{subfigure}
		\begin{subfigure}{.45\linewidth}
			\centering
			\includegraphics[width=\linewidth]{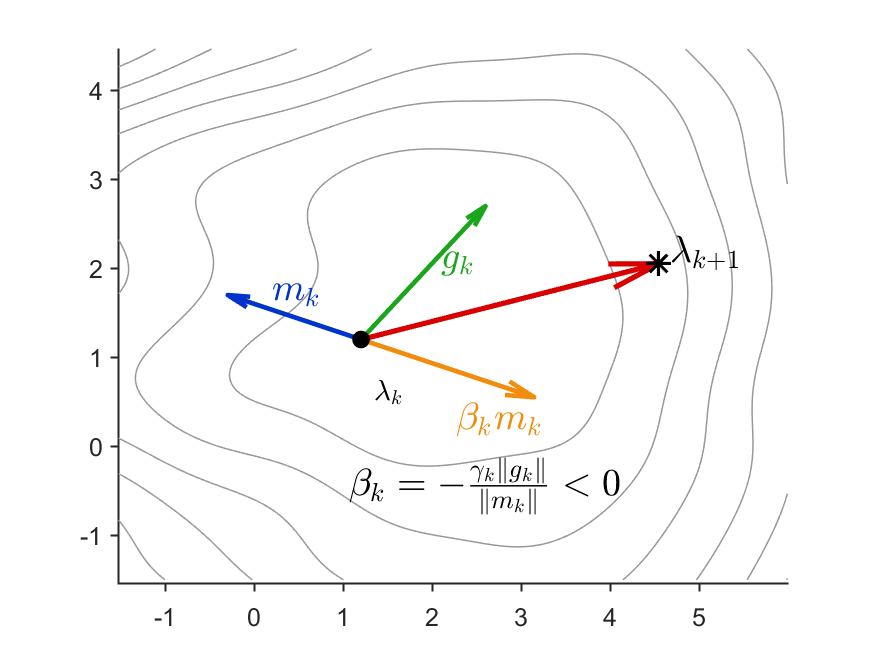}
			\caption{Unfavorable momentum.}
		\end{subfigure}
		\caption{Conceptual illustration of the dual inertial update $\lambda_{k+1}=\lambda_k+\gamma_k g_k+\beta_km_k$, where $g_k=-(Ax_{k+1}-y_{k+1})$ is the gradient, $m_k=\lambda_k-\lambda_{k-1}$ is a historical momentum, and the adaptive extrapolation $\beta_k={\rm sign} \big(\langle m_k,g_k\rangle\big)\frac{\gamma_k\|g_k\|}{\|m_k\|}$.}\label{fig:momentum}
	\end{figure}
	
	\section{Algorithm description}\label{sec2}
	By introducing an auxiliary variable $y = Ax$, the standard reformulation of (\ref{op}) is the following separable optimization problem:
	\begin{equation}\label{p}
		\min_{x,y} f(x)+g(y),~{\rm s.t.}~Ax-y=0.
	\end{equation}
	The augmented Lagrangian (AL) function for (\ref{p}) is defined as follows:
	\begin{equation}\label{eq:ALF}
		\mathcal{L}_\rho(x,y,\lambda)=f(x)+g(y)-\langle \lambda, Ax-y \rangle+\frac{\rho}{2}\|Ax-y\|^2,
	\end{equation}
	where $\lambda$ is the Lagrangian multiplier and $\rho$ is a penalty parameter. Proximal ADMM belongs to the class of AL methods that use the AL technique to handle constraints and update variable in a primal-dual framework.
	\[
	\left\{
	\begin{aligned}
		&x_{k+1} = \arg\min_x \left\{\mathcal{L}_{\rho_k}(x,y_k,\lambda_k)+\frac{1}{2}\|x-x_k\|^2_{H_k}\right\},\\
		&y_{k+1}=\arg\min_y \left\{\mathcal{L}_{\rho_k}(x_{k+1},y,\lambda_k)+\frac{1}{2}\|y-y_k\|^2_{G_k}\right\},\\
		&\lambda_{k+1}=\lambda_k-\rho_k(Ax_{k+1}-y_{k+1}),
	\end{aligned}
	\right.
	\]
	where the proximal terms $H_k,G_k\succ 0$ can improve the convergence behavior and/or facilitate subproblem computation  \cite{bolte2014proximal,Bot2020proximal,yang2022proximal}. In many cases, one chooses $H_k=\mu_k I_n-\rho_k A^\top A$ with $\mu_k>\rho_k\|A^\top A\|$ to avoid costly matrix inversions. The same applies to $G_k$. 
	Following the nonconvex inertial ADMM in \cite{hien2024inertial,hien2022inertial}, we introduce inertial extrapolation into each subproblem to update the primal variables $x$ and $y$. Note that the dual variable $\lambda$ can be viewed as a gradient ascent step:
	\[\lambda_{k+1}=\lambda_k+\rho_k g_k,\]
	where $g_k=-(Ax_{k+1}-y_{k+1})$ is the gradient of (\ref{eq:ALF}) with respect to $\lambda$. 
	In momentum gradient methods, historical momentum may become inconsistent with the current gradient, introducing update bias in complex or nonstationary settings \cite{hadjisavvas2026heavy,lessard2016analysis,o2015adaptive}. As illustrated in Fig. \ref{fig:momentum}, we propose a trajectory-driven inertial step size. The adaptive step size $\beta_k$ ensures that the momentum remains aligned with the gradient, accelerating progress and suppressing oscillations. The complete algorithm is summarized in Algorithm \ref{alg1}.

	\begin{algorithm}
		\caption{Adaptive inertial proximal ADMM (AIP-ADMM)}\label{alg1}
		\begin{algorithmic}[1]
	        \Require $c_\alpha$, $c_\rho$, $c_\mu$, $c_\eta$, $c_\gamma$ and $\Lambda$.
			\State Initialize $(x_1,y_1)$, $\lambda_1\in \mathbb{B}_\Lambda$ and let $(x_0,y_0,\lambda_0)=(x_1,y_1,\lambda_1)$. 
			
			\For{$k=1,2,\cdots,K$}
			
			\State Compute $\bar{x}_k=x_k+\alpha_k(x_k-x_{k-1})$ with $\alpha_k=c_\alpha k^{-1/3}$. Update $x_{k+1}$ via $\rho_k=c_\rho k^{1/3}$, $\mu_k=c_\mu k^{1/3}$, $H_k=\mu_k I_n-\rho_k A^\top A$ and
			\begin{equation}\label{eq:x-update}
            x_{k+1}=\arg\min_{x} \left\{\mathcal{L}_{\rho_k}(x,y_k,\lambda_k)+\frac{1}{2}\|x-\bar{x}_k\|^2_{H_k}\right\}.
            \end{equation}
			
			\State Compute $\bar{y}_k=y_k+\alpha_k(y_k-y_{k-1})$. Update $y_{k+1}$ via $\eta_k=c_\eta k^{1/3}$ and
			\begin{equation}\label{eq:y-update}
            y_{k+1}=\arg\min_y \left\{\mathcal{L}_{\rho_k}(x_{k+1},y,\lambda_k)+\frac{\eta_k}{2}\|y-\bar{y}_k\|^2\right\}.
            \end{equation}
			
			\State Compute $\gamma_k=\frac{c_\gamma k^{-1/3}}{\log^2(k+2)}$ and 
            \begin{equation}\label{eq:dual-extra}
            \beta_k={\rm sign} \big(\langle \lambda_k-\lambda_{k-1},y_{k+1}-Ax_{k+1}\rangle\big)
            \frac{\gamma_k\|Ax_{k+1}-y_{k+1}\|}{\|\lambda_k-\lambda_{k-1}\|}.
            \end{equation}

			\State Compute $\bar{\lambda}_k=\Pi_{\mathbb{B}_\Lambda}\big(\lambda_k+\beta_k(\lambda_k-\lambda_{k-1})\big)$ and update $\lambda_{k+1}$ via
			\begin{equation}\label{eq:lambda-update}
            \lambda_{k+1}=\Pi_{\mathbb{B}_\Lambda}\big(\bar{\lambda}_k-\gamma_k(Ax_{k+1}-y_{k+1})\big).
            \end{equation}
			
			\EndFor
		\end{algorithmic}
     \end{algorithm}
     
     \begin{remark}
     	(i) The major computation cost lies in updating \eqref{eq:x-update} and \eqref{eq:y-update}. These updates amount to evaluating proximal operators\footnote{The proximal operator of a function $f$ at $x$ is defined by ${\rm Prox}_f(x) =\arg\min_z \{f(z) + \frac{1}{2} ‖z-x‖^2\}$.}. In many situations, this can be done efficiently, as discussed in \cite{attouch2010proximal,hare2009computing,hou2026efficient}, For example, the updates for the nonconvex sparse penalties SCAD and MCP reduce to element-wise thresholding operations. In the numerical experiments of Section \ref{sec4}, we solve the SCAD/MCP subproblems using closed-form formulas instead of inner iterative solvers.
     	
     	(ii) Apart from inertial momentum, the main difference between Algorithm \ref{alg1} and proximal ADMM is the modified dual update (\ref{eq:lambda-update}), which introduces a discounted step size $\gamma_k$ and projections $\Pi_{\mathbb{B}_\Lambda}$. The former is designed to guarantee convergence, while the latter bounds the dual variables and controls their differences during iterations. 
     	Combining $\lambda_k,\bar{\lambda}_k\in \mathbb{B}_\Lambda$ with the nonexpansiveness of Euclidean projection gives
     	\begin{equation}\label{eq:dual-diff-bound}
     		\|\lambda_{k+1}-\bar{\lambda}_k\|\leq \|\bar{\lambda}_k-\bar{\lambda}_k+\gamma_k(Ax_{k+1}-y_{k+1})\|
     		=\gamma_k\|Ax_{k+1}-y_{k+1}\|.
     	\end{equation}	
     	More details are provided in Lemmas \ref{lem:bound-dual} and \ref{lem:merit-dec}.

     \end{remark}

    \section{Convergence analysis}\label{sec3}
    This section presents the main properties of Algorithm \ref{alg1}. The goal is to find an $\varepsilon$-stationary point of problem (\ref{p}).
    A Karush-Kuhn-Tucker (KKT) triple $(x,y,\lambda)$ satisfies
    \[
    0\in \partial f(x)-A^\top \lambda,~
    0\in \partial g(y)+\lambda,~
    Ax-y=0,
    \]
    where $\partial f$ denotes the set of general subgradients of $f$, as defined in \cite[Definition 8.3]{rockafellar1998variational}. The above KKT condition provides an optimality measure for problem (\ref{p}).
    \begin{definition}\label{def:KKT}
    	A triple $(\hat{x},\hat{y},\hat{\lambda})$ is called an $\varepsilon$-stationary point of problem (\ref{p}) if
    	\[
    	{\rm dist}(\partial f(\hat{x}),A^\top \hat{\lambda}) \leq \varepsilon,~
    	{\rm dist}(\partial g(\hat{y}),-\hat{\lambda})\leq \varepsilon,~
    	\|A\hat{x}-\hat{y}\| \leq \varepsilon.
    	\]
    \end{definition}
    Before establishing the convergence analysis, we clarify the following assumptions.
    \begin{assumption}\label{ass1}
    	(i) \(g\) is \(L_g\)-Lipschitz continuous.
    	
    	(ii) $f$ and $g$ are lower bounded by \(f^*>-\infty\) and \(g^*>-\infty\), respectively. 
    	
    \end{assumption}
    Assumption \ref{ass1} (i) ensures a bounded subgradient for $g$. This requirement imposes a continuity assumption on only one block. 
    Assumption \ref{ass1} (ii) is standard and establishes a lower bound for the merit function. 
The following lemma establishes inequalities for the inertial terms of the primal variables $x$ and $y$.
\begin{lemma}[Primal-inertia inequalities]\label{lem:inertial-inequ}
	By the definitions of $\bar{x}^k$ and $\bar{y}^k$, for inertial parameter $\alpha_k\in [0,1)$ and $H\succ0$, we have the following conclusions:
	\begin{align}
		\|x_k-\bar{x}_k\|^2_H-\|x_{k+1}-\bar{x}_k\|^2_H
		\leq &\alpha_k\|x_k-x_{k-1}\|^2_H-(1-\alpha_k)\|x_{k+1}-x_k\|^2_H,\label{eq:inertial-inequ:ii:x}\\
		\|y_k-\bar{y}_k\|^2-\|y_{k+1}-\bar{y}_k\|^2
		\leq &\alpha_k\|y_k-y_{k-1}\|^2-(1-\alpha_k)\|y_{k+1}-y_k\|^2.\label{eq:inertial-inequ:ii:y}
	\end{align}
\end{lemma}
	\begin{proof}
		By the definition of $\bar{x}_k$, for inertial parameter $\alpha_k\in [0,1)$ and positive definite matrix $H$, we have
		\[\begin{aligned}
			&\|x_k-\bar{x}_k\|^2_H-\|x_{k+1}-\bar{x}_k\|^2_H\\
            =&\alpha_k^2\|x_k-x_{k-1}\|^2_H-\|x_k-x_{k+1}+\alpha_k(x_k-x_{k-1})\|^2_H\\
			=& -\|x_{k+1}-x_k\|^2_H-2\alpha_k\langle x_k-x_{k+1}, H(x_k-x_{k-1})\rangle\\
            =&-(1-\alpha_k)\|x_{k+1}-x_k\|^2_H+\alpha_k\|x_k-x_{k-1}\|^2_H\\
            &-\alpha_k\big(\|x_{k+1}-x_k\|^2_H-2\langle x_{k+1}-x_k,H (x_k-x_{k-1})\rangle+\|x_k-x_{k-1}\|^2_H\big)\\
            =& -(1-\alpha_k)\|x_{k+1}-x_k\|^2_H+\alpha_k\|x_k-x_{k-1}\|^2_H-\alpha_k\|x_{k+1}-x_k-(x_k-x_{k-1})\|^2_H\\
			\leq & -(1-\alpha_k)\|x_{k+1}-x_k\|^2_H+\alpha_k\|x_k-x_{k-1}\|^2_H.
		\end{aligned}\]
		Similarly, we can obtain the inequality \eqref{eq:inertial-inequ:ii:y}.
	\end{proof}

As discussed above, the convergence analysis of nonconvex ADMM-type methods usually depends on proving a sufficient descent property for a merit function derived from the AL function. However, since ADMM belongs to the class of primal-dual algorithms, the dual update introduces an ascent term, commonly involving $\|Ax_{k+1}-y_{k+1}\|$. The following lemma controls this ascent term without requiring smoothness.
\begin{lemma}[Feasibility control]\label{lem:bound-dual}
	Suppose Assumption \ref{ass1} (i) holds, and consider $\{(x_k,y_k,\lambda_k)\}$ generated by Algorithm \ref{alg1}. Then
	\[
	\|\lambda_k\|\leq \Lambda,~\|\bar{\lambda}_k\|\leq \Lambda,
	\]
	and
	\[
	\|Ax_{k+1}-y_{k+1} \| \leq \frac{\eta_k}{\rho_k}\|y_{k+1}-\bar{y}_k\|+\frac{L_g+\Lambda}{\rho_k}.
	\]
\end{lemma}
\begin{proof}
	The multiplier bound is immediate from $\bar{\lambda}_1=\lambda_1\in\mathbb B_\Lambda$ and the projected updates of $\bar{\lambda}_k$ and $\lambda_{k+1}$.
	From the optimality condition of the $y$-subproblem (\ref{eq:y-update}), we have
	\[
	0\in \partial g(y_{k+1})+\lambda_k-\rho_k (Ax_{k+1}-y_{k+1})+\eta_k(y_{k+1}-\bar{y}_k).
	\]
	Thus there exists \(s_{k+1}\in\partial g(y_{k+1})\) such that
	\[
	\rho_k(Ax_{k+1}-y_{k+1})=s_{k+1}+\lambda_k+\eta_k(y_{k+1}-\bar{y}_k).
	\]
	Since \(g\) is \(L_g\)-Lipschitz by Assumption \ref{ass1} (i), every limiting subgradient satisfies \(\|s_{k+1}\|\leq L_g\). Then, we have
	\[
	\|Ax_{k+1}-y_{k+1}\|
	\leq \frac{L_g+\Lambda}{\rho_k}+\frac{\eta_k}{\rho_k}\|y_{k+1}-\bar{y}_k\|.
	\]
	The proof is completed.
\end{proof}

Using Lemmas \ref{lem:inertial-inequ} and \ref{lem:bound-dual}, we next prove the monotonic decrease of a merit function based on the AL function. 
\begin{lemma}[Decrease of merit function]\label{lem:merit-dec}
	Define the merit function
	\[
		\psi_k=\mathcal{L}_{\rho_k}(x_k,y_k,\lambda_k)+\frac{\alpha_k}{2}\|x_k-x_{k-1}\|^2_{H_k}
		+\frac{\alpha_k \eta_k}{2}\|y_k-y_{k-1}\|^2+\frac{M_k\alpha_k^2\eta_k^2}{\rho_k^2}\|y_k-y_{k-1}\|^2.
	\]
	Suppose Assumption \ref{ass1} (i) holds. For the sequence $\{(x_k,y_k,\lambda_k)\}$ generated in Algorithm \ref{alg1}, we have
	\begin{equation}\label{eq:merit}
		\psi_{k+1}-\psi_k\leq -\Gamma_1 \|x_{k+1}-x_k\|^2-\Gamma_2\|y_{k+1}-y_k\|^2+\frac{M_k}{\rho_k^2}(L_g+\Lambda)^2,
	\end{equation}
	where $M_k=4\gamma_k+\rho_{k+1}-\rho_k$, $\Gamma_1=\frac{1}{2}\big((1-\alpha_k)\sigma_{\min}(H_k)-\alpha_{k+1}\sigma_{\max}(H_{k+1})\big)$ and $\Gamma_2=\frac{(1-\alpha_k)\eta_k}{2}-\frac{\alpha_{k+1}\eta_{k+1}}{2}-2\left(\frac{M_k\eta_k^2}{\rho_k^2}+\frac{M_{k+1}\alpha_{k+1}^2\eta_{k+1}^2}{\rho_{k+1}^2}\right)$.
\end{lemma}
\begin{proof} 
	From (\ref{eq:x-update}), we have
	\[
		\mathcal{L}_{\rho_k}(x_{k+1},y_k,\lambda_k)+\frac{1}{2}\|x_{k+1}-\bar{x}_k\|^2_{H_k}
		\leq \mathcal{L}_{\rho_k}(x_k,y_k,\lambda_k)+\frac{1}{2}\|x_k-\bar{x}_k\|^2_{H_k},
	\]
	which together with (\ref{eq:inertial-inequ:ii:x}), immediately implies
	\begin{equation}\label{xdec}
		\mathcal{L}_{\rho_k}(x_{k+1},y_k,\lambda_k)-\mathcal{L}_{\rho_k}(x_k,y_k,\lambda_k)
		\leq \frac{\alpha_k}{2}\|x_k-x_{k-1}\|^2_{H_k}-\frac{(1-\alpha_k)}{2}\|x_{k+1}-x_k\|^2_{H_k}.
	\end{equation}
	From (\ref{eq:y-update}), we have
	\[
		\mathcal{L}_{\rho_k}(x_{k+1},y_{k+1},\lambda_k)+\frac{\eta_k}{2}\|y_{k+1}-\bar{y}_k\|^2
		\leq \mathcal{L}_{\rho_k}(x_{k+1},y_k,\lambda_k)+\frac{\eta_k}{2}\|y_k-\bar{y}_k\|^2,
	\]
	which together with (\ref{eq:inertial-inequ:ii:y}), immediately implies
	\begin{equation}\label{ydec}
		\mathcal{L}_{\rho_k}(x_{k+1},y_{k+1},\lambda_k)-\mathcal{L}_{\rho_k}(x_{k+1},y_k,\lambda_k)
		\leq \frac{\eta_k}{2} \big(\alpha_k\|y_k-y_{k-1}\|^2-\frac{1-\alpha_k}{2}\|y_{k+1}-y_k\|^2\big).
	\end{equation}
	From (\ref{eq:lambda-update}) and (\ref{eq:dual-diff-bound}), we have
	\begin{align}
		\mathcal{L}_{\rho_k}(x_{k+1},y_{k+1},\lambda_{k+1})- \mathcal{L}_{\rho_k}(x_{k+1},y_{k+1},\bar{\lambda}_k)
		=& \langle Ax_{k+1}-y_{k+1},\bar{\lambda}_k-\lambda_{k+1}\rangle\nonumber\\
		\leq & \|Ax_{k+1}-y_{k+1}\|\,\|\bar{\lambda}_k-\lambda_{k+1}\|\nonumber\\
		\leq & \gamma_k\|Ax_{k+1}-y_{k+1}\|^2,
	\end{align}
	where the second inequality follows from \(\lambda_k,\bar{\lambda}_k\in\mathbb B_\Lambda\). 
	Similarly, from (\ref{eq:dual-extra}), we have
	\begin{align}
		\mathcal{L}_{\rho_k}(x_{k+1},y_{k+1},\bar{\lambda}_k)- \mathcal{L}_{\rho_k}(x_{k+1},y_{k+1},\lambda_k)
		\leq& \| Ax_{k+1}-y_{k+1}\|\,\|\lambda_k-\bar{\lambda}_k\|\nonumber\\
		\leq & \beta_k\|Ax_{k+1}-y_{k+1}\|\,\|\lambda_k-\lambda_{k-1}\|\nonumber\\
		= & \gamma_k\|Ax_{k+1}-y_{k+1}\|^2.
	\end{align}
	Since the penalty parameter changes with $k$,
	\begin{equation}\label{rhodec}
		\mathcal{L}_{\rho_{k+1}}(x_{k+1},y_{k+1},\lambda_{k+1})-\mathcal{L}_{\rho_k}(x_{k+1},y_{k+1},\lambda_{k+1})
		\leq\frac{\rho_{k+1}-\rho_k}{2}\|Ax_{k+1}-y_{k+1}\|^2.
	\end{equation}
	Combining (\ref{xdec})-(\ref{rhodec}) with Lemma \ref{lem:bound-dual} and the definition of $\bar{y}_k$, we have
	\[\begin{aligned}
		&\mathcal{L}_{\rho_{k+1}}(x_{k+1},y_{k+1},\lambda_{k+1})-\mathcal{L}_{\rho_k}(x_k,y_k,\lambda_k)\\
		\leq&\frac{\alpha_k}{2}\left(\|x_k-x_{k-1}\|^2_{H_k}+\eta_k\|y_k-y_{k-1}\|^2\right)
		-\frac{1-\alpha_k}{2}\left(\|x_{k+1}-x_k\|^2_{H_k}+\eta_k\|y_{k+1}-y_k\|^2\right)\\
		&+\left(2\gamma_k+\frac{\rho_{k+1}-\rho_k}{2}\right)\|Ax_{k+1}-y_{k+1}\|^2.\\
		\leq&\frac{\alpha_k}{2}\left(\|x_k-x_{k-1}\|^2_{H_k}+\eta_k\|y_k-y_{k-1}\|^2\right)-\frac{1-\alpha_k}{2}\left(\|x_{k+1}-x_k\|^2_{H_k}+\eta_k\|y_{k+1}-y_k\|^2\right)\\
		&+\frac{2M_k\eta_k^2}{\rho_k^2}\left(\|y_{k+1}-y_k\|^2+\alpha_k^2 \|y_k-y_{k-1}\|^2\right)+\frac{M_k}{\rho_k^2}(L_g+\Lambda)^2.
	\end{aligned}\]
	where $M_k=4\gamma_k+\rho_{k+1}-\rho_k$. 
	By definition of the merit function $\psi_k$, we have
	\[\begin{aligned}
		\psi_{k+1}-\psi_k\leq&\frac{\alpha_{k+1}}{2} \left(\|x_{k+1}-x_k\|^2_{H_{k+1}}+\eta_{k+1}\|y_{k+1}-y_k\|^2\right)\\
		&-\frac{1-\alpha_k}{2}\left(\|x_{k+1}-x_k\|^2_{H_k}+\eta_k\|y_{k+1}-y_k\|^2\right)\\
		&+2\left(\frac{M_k\eta_k^2}{\rho_k^2}+\frac{M_{k+1}\alpha_{k+1}^2\eta_{k+1}^2}{\rho_{k+1}^2}\right)\|y_{k+1}-y_k\|^2+\frac{M_k}{\rho_k^2}(L_g+\Lambda)^2\\
		\leq&-\Gamma_1 \|x_{k+1}-x_k\|^2-\Gamma_2\|y_{k+1}-y_k\|^2+\frac{M_k}{\rho_k^2}(L_g+\Lambda)^2.
	\end{aligned}\]
	The proof is completed.
\end{proof}

The merit function $\psi_k$ contains two terms: the AL function $\mathcal{L}_{\rho_k}$ and the nonnegative difference terms. The only possibly negative part of $\mathcal L_{\rho_k}$ is the linear multiplier term. For any $k\geq 1$, completing the square in the residual yields
\[\begin{aligned}
	&-\langle\lambda_k,Ax_k-y_k\rangle+\frac{\rho_k}{2}\|Ax_k-y_k\|^2\\
	=&\frac{\rho_k}{2}\left\|Ax_k-y_k-\frac{\lambda_k}{\rho_k}\right\|^2-\frac{\|\lambda_k\|^2}{2\rho_k}
	\geq -\frac{\|\lambda_k\|^2}{2\rho_k} \geq -\frac{\Lambda^2}{2c_\rho}.
\end{aligned}\]
Using $f(x_k)\geq f^*$ and $g(y_k)\geq g^*$ by Assumption \ref{ass1} (ii), we obtain the lower bound $\psi_k\geq\psi^*:=f^*+g^*-\frac{\Lambda^2}{2c_\rho}$. 
The theorem below derives the cumulative bound for the descent terms in Lemma \ref{lem:merit-dec}.
\begin{theorem}[Cumulative bound]\label{the:sum-bound}
	Suppose Assumption \ref{ass1} holds, and consider the sequence $\{(x_k,y_k,\lambda_k)\}$ generated in Algorithm \ref{alg1}. Let $c_\gamma>0$, $c_\rho>0$, $c_\mu>c_\rho\sigma_{\max}(A^\top A)$, $0<c_\eta \leq \frac{3c_\rho^2}{32(12 c_\gamma+ c_\rho)}$, $0\leq c_\alpha \leq \frac{1}{4} \min\left\{ c_\eta,\frac{c_\mu-c_\rho\sigma_{\max}(A^\top A)}{c_\mu-c_\rho\sigma_{\min}(A^\top A)}\right\}$. There exists a constant $\mathcal{C}$ such that
	\[
	\sum_{k=1}^{K} k^{-1/3} \big((k^{1/3} \|x_{k+1}-x_k\|)^2+(k^{1/3} \|y_{k+1}-y_k\|)^2\big)
	\leq 8\mathcal{C}.
	\]
\end{theorem}
\begin{proof}
	First, we bound the terms $\Gamma_1$ and $\Gamma_2$ in (\ref{eq:merit}). For $\Gamma_1$, the minimum and maximum eigenvalues of $H_k$ are $\sigma_{\min}(H_k)=k^{1/3}(c_\mu-c_\rho\sigma_{\max}(A^\top A))$ and $\sigma_{\max}(H_k)=k^{1/3}(c_\mu-c_\rho\sigma_{\min}(A^\top A))$. Then we have
	\[\begin{aligned}
		\Gamma_1&= \frac{k^{1/3}}{2}(c_\mu-c_\rho\sigma_{\max}(A^\top A)-\frac{c_\alpha}{2}(c_\mu-c_\rho\sigma_{\max}(A^\top A))-\frac{c_\alpha}{2}(c_\mu-c_\rho\sigma_{\min}(A^\top A))\\
		&\overset{(i)}{\geq} \frac{k^{1/3}}{2}\big(c_\mu-c_\rho\sigma_{\max}(A^\top A)\big)-c_\alpha \big(c_\mu-c_\rho\sigma_{\min}(A^\top A)\big) \\
		&\overset{(ii)}{\geq}  \frac{k^{1/3}}{4}\big(c_\mu-c_\rho\sigma_{\max}(A^\top A)\big) ,
	\end{aligned}\]
	where $(i)$ holds by $\sigma_{\max}(A^\top A)\geq \sigma_{\min}(A^\top A)$ and $(ii)$ holds by $c_\alpha \leq \frac{c_\mu-c_\rho\sigma_{\max}(A^\top A)}{4\big(c_\mu-c_\rho\sigma_{\min}(A^\top A)\big)}$. 
	It follows from the first-order characterization that
	\begin{equation}\label{eq:rhok1-rhok}
		\rho_{k+1}-\rho_k=c_\rho\big((k+1)^{1/3}-k^{1/3}\big)
		\leq \frac{c_\rho}{3}k^{-2/3}\leq \frac{c_\rho}{3}k^{-1/3}.
	\end{equation}
	Since $\gamma_k\leq c_\gamma k^{-1/3}$, we have
	\[
	M_k=4\gamma_k+\rho_{k+1}-\rho_k\leq \left(4c_\gamma+ \frac{c_\rho}{3}\right)k^{-1/3}.
	\]
	Similarly, for $\Gamma_2$, we have
	\[\begin{aligned}
		\Gamma_2\overset{(i)}{\geq} &\frac{c_\eta }{4}k^{1/3}-2c_\eta^2\left(\frac{4c_\gamma}{c_\rho^2}+ \frac{1}{3c_\rho}\right)\left(k^{-1/3}+c_\alpha^2 (k+1)^{-1}\right)\\
		\overset{(ii)}{\geq} & \left(\frac{1}{4}-4c_\eta\left(\frac{4c_\gamma}{c_\rho^2}+ \frac{1}{3c_\rho}\right)\right) c_\eta k^{1/3}\\
		\overset{(iii)}{\geq} & \frac{c_\eta}{8} k^{1/3},
	\end{aligned}\]
	where $(i)$ holds by $c_\alpha\leq c_\eta/4$, $(ii)$ holds by $k^{-1/3}\leq 1\leq k^{1/3}$ and $c_\alpha^2(k+1)^{-1}\leq k^{1/3}$ for $k\geq 1$, and $(iii)$ holds by $c_\eta \leq  \frac{3c_\rho^2}{32(12 c_\gamma+ c_\rho)}$. Finally, by (\ref{eq:rhok1-rhok}), we have
	\[
		\frac{M_k}{\rho_k^2}(L_g+\Lambda)^2= \left(\frac{4\gamma_k}{\rho_k^2}+\frac{\rho_{k+1}-\rho_k}{{\rho_k^2}}\right)(L_g+\Lambda)^2
		\leq \frac{4c_\gamma(L_g+\Lambda)^2}{c_\rho^2 k\log^2(k+2)}+\frac{(L_g+\Lambda)^2}{3c_\rho}k^{-4/3}.
	\]
	Telescoping (\ref{eq:merit}) from $k = 1,\dots, K$ gives
	\[\begin{aligned}
		&\sum_{k=1}^{K}\frac{c_\mu-c_\rho\sigma_{\max}(A^\top A)}{4} k^{1/3}\|x_{k+1}-x_k\|^2+\sum_{k=1}^{K}\frac{c_\eta}{8} k^{1/3}\|y_{k+1}-y_k\|^2\\
		\leq&\psi_1-\psi^*+\sum_{k=1}^{K}\frac{4c_\gamma(L_g+\Lambda)^2}{c_\rho^2 k\log^2(k+2)}+\sum_{k=1}^{K}\frac{(L_g+\Lambda)^2}{3c_\rho}k^{-4/3}.
	\end{aligned}\]
	Thus, we have
	\[\begin{aligned}
		&\sum_{k=1}^{K} k^{-1/3} \big((k^{1/3} \|x_{k+1}-x_k\|)^2+(k^{1/3} \|y_{k+1}-y_k\|)^2\big)\\
		=&\sum_{k=1}^{K} k^{1/3}\|x_{k+1}-x_k\|^2+\sum_{k=1}^{K} k^{1/3}\|y_{k+1}-y_k\|^2
		\leq 8\mathcal{C},
	\end{aligned}\]
	where $\mathcal{C}:=\frac{3c_\rho^2(\psi_1-\psi^*)+(12c_1 c_\gamma+c_2 c_\rho )(L_g+\Lambda)^2}{3c_\rho^2\min \left\{2c_\mu-2c_\rho\sigma_{\max}(A^\top A), c_\eta\right\}}$ with $c_1\geq \sum_{k=1}^{\infty}\frac{1}{k\log^2(k+2)}$ and $c_2\geq \sum_{k=1}^{\infty}k^{-4/3}$. The proof is completed.
\end{proof}

Finally, we prove the main convergence result for Algorithm \ref{alg1}.
\begin{theorem}[Complexity]\label{the:complexity}
	Consider the sequence $\{w_k\}$ generated in Algorithm \ref{alg1} and denote $\tilde{\lambda}_{k+1}=\lambda_k-\rho_k(Ax_{k+1}-y_{k+1})$. 
	Under the conditions of Theorem \ref{the:sum-bound}, for any $K>2$, there exists $\kappa\in\big[\lceil K/2\rceil,K\big]$ such that
	\[\begin{aligned}
		{\rm dist}(\partial f(x_{\kappa+1}),A^\top \tilde{\lambda}_{\kappa+1})
		&\leq 16\big(c_\rho \|A\|+(1+c_\alpha)(c_\mu -c_\rho \|A^\top A\|)\big)\sqrt{\mathcal{C}}(K+1)^{-1/3},\\
		{\rm dist}(\partial g(y_{\kappa+1}),-\tilde{\lambda}_{\kappa+1})
		&\leq  16c_\eta(1+c_\alpha) \sqrt{\mathcal{C}}(K+1)^{-1/3},\\
		\|Ax_\kappa-y_\kappa\|&\leq\frac{2}{c_\rho}\big(16c_\eta(1+c_\alpha)\sqrt{\mathcal{C}}+L_g+\Lambda\big)(K-1)^{-1/3}.
	\end{aligned}\]
\end{theorem}
\begin{proof}
	Since $x_0=x_1$ and $(k-1)^{-1/3}\geq k^{-1/3}$ for $k>1$, it has
	\[
		\sum_{k=1}^{K}k^{-1/3}\|x_k-x_{k-1}\|^2\leq\sum_{k=1}^{K}k^{-1/3}\|x_{k+1}-x_k\|^2
		\leq\sum_{k=1}^{K}k^{-1/3}(k^{1/3} \|x_{k+1}-x_k\|)^2.
	\]
	Similarly, it follows from $y_0=y_1$ that
	\[
		\sum_{k=1}^{K}k^{-1/3}\|y_k-y_{k-1}\|^2\leq\sum_{k=1}^{K}k^{-1/3}\|y_{k+1}-y_k\|^2
		\leq\sum_{k=1}^{K}k^{-1/3}(k^{1/3} \|y_{k+1}-y_k\|)^2.
	\]
	By Theorem \ref{the:sum-bound}, for $K>2$
	\[\begin{aligned}
		\min_{\lceil K/2\rceil\leq k\leq K}&\left(\sum_{k=\lceil K/2\rceil}^{K}k^{-1/3}\right)
		\big(\|x_k-x_{k-1}\|^2+\|y_k-y_{k-1}\|^2\\
		&\qquad+(k^{1/3}\|y_{k+1}-y_k\|)^2+(k^{1/3} \|x_{k+1}-x_k\|)^2\big)
		\leq 16\mathcal{C}.
	\end{aligned}\]
	Since
	\[
	\sum_{k=\lceil K/2\rceil}^{K}k^{-1/3}
	\geq \frac14(K+1)^{2/3},
	\]
	there exists $\kappa\in\big[\lceil K/2\rceil,K\big]$ such that
	\[
		\big(\kappa^{1/3} \|x_{\kappa+1}-x_\kappa\|\big)^2+\big(\kappa^{1/3}\|y_{\kappa+1}-y_\kappa\|\big)^2
		+\|x_\kappa-x_{\kappa-1}\|^2+\|y_\kappa-y_{\kappa-1}\|^2
		\leq 64\mathcal{C}(K+1)^{-2/3}.
	\]
	Using Cauchy-Schwarz inequality gives
	\begin{equation}\label{eq:diff-bound}
		\kappa^{1/3} \|x_{\kappa+1}-x_\kappa\|+\kappa^{1/3}\|y_{\kappa+1}-y_\kappa\|+\|x_\kappa-x_{\kappa-1}\|
		+\|y_\kappa-y_{\kappa-1}\|\leq 16\sqrt{\mathcal{C}}(K+1)^{-1/3}.
	\end{equation}
	It follows from (\ref{eq:x-update}) that
	\[0\in \partial f(x_{k+1})-A^\top(\lambda_k-\rho_k(Ax_{k+1}-y_k))+H_k(x_{k+1}-\bar{x}_k).\]
	Similarly, using the definition of $\tilde{\lambda}_{k+1}$ and (\ref{eq:diff-bound}), we have
	\[\begin{aligned}
		&{\rm dist}(\partial f(x_{\kappa+1}),A^\top \tilde{\lambda}_{\kappa+1})\\
		=&\rho_\kappa\|A\|\|y_{\kappa+1}-y_\kappa\|+ \|H_\kappa\|\|x_{\kappa+1}-\bar{x}_\kappa\|\\
		\leq&\rho_\kappa\|A\|\|y_{\kappa+1}-y_\kappa\|+\|H_\kappa\|(\|x_{\kappa+1}-x_\kappa\|+\alpha_\kappa\|x_\kappa-x_{\kappa-1}\|)\\
		= &c_\rho \|A\|\kappa^{1/3}\|y_{\kappa+1}-y_\kappa\|
		+(c_\mu -c_\rho \|A^\top A\|) (\kappa^{1/3}\|x_{\kappa+1}-x_\kappa\|+c_\alpha\|x_\kappa-x_{\kappa-1}\|)\\
		\leq& 16\big(c_\rho \|A\|+(1+c_\alpha)(c_\mu -c_\rho \|A^\top A\|)\big)\sqrt{\mathcal{C}}(K+1)^{-1/3}.
	\end{aligned}\]
	It follows from (\ref{eq:y-update}) that
	\[0\in \partial g(y_{k+1})+\lambda_k-\rho_k(Ax_{k+1}-y_{k+1})+\eta_k(y_{k+1}-\bar{y}_k).\]
	By the definition of $\tilde{\lambda}_{k+1}$ and (\ref{eq:diff-bound}), we have
	\[\begin{aligned}
		{\rm dist}(\partial g(y_{\kappa+1}),-\tilde{\lambda}_{\kappa+1})= \eta_\kappa\|y_{\kappa+1}-\bar{y}_\kappa\|
		\leq &\eta_\kappa(\|y_{\kappa+1}-y_\kappa\|+\alpha_\kappa\|y_\kappa-y_{\kappa-1}\|)\\
		= &c_\eta\kappa^{1/3} \|y_{\kappa+1}-y_\kappa\|+c_\alpha c_\eta \|y_\kappa-y_{\kappa-1}\|\\
		\leq & 16c_\eta(1+c_\alpha) \sqrt{\mathcal{C}}(K+1)^{-1/3}.
	\end{aligned}\]
	Finally, using Lemma \ref{lem:bound-dual} and
	\[
	\rho_{\kappa}=c_\rho \kappa^{1/3}\geq c_\rho \left(\frac{K-1}{2}\right)^{1/3}\geq \frac{c_\rho}{2}(K-1)^{1/3},
	\]
	we obtain
	\[\begin{aligned}
		\|Ax_{\kappa+1}-y_{\kappa+1}\|
		\leq &\frac{c_\eta }{\rho_\kappa}(\kappa^{1/3}\|y_{\kappa+1}-y_\kappa\|+c_\alpha\|y_\kappa-y_{\kappa-1}\|)+\frac{L_g+\Lambda}{\rho_\kappa}\\
		\leq & \frac{2}{c_\rho}\left(16c_\eta(1+c_\alpha) \sqrt{\mathcal{C}}(K+1)^{-1/3}+L_g+\Lambda\right)(K-1)^{-1/3}\\
		\leq & \frac{2}{c_\rho}\left(16c_\eta (1+c_\alpha)\sqrt{\mathcal{C}}+L_g+\Lambda\right)(K-1)^{-1/3}.
	\end{aligned}\]
	The proof is completed.
\end{proof}
Theorem \ref{the:complexity} establishes that, given an error of $\epsilon>0$, our algorithm achieves an iteration complexity of $\mathcal{O}(\epsilon^{-3})$.

\section{Experiments}\label{sec4}
In this section, we first present a concrete example to illustrate the empirical performance and convergence behavior of AIP-ADMM. Then, we compare the proposed method with several baselines on the phase retrieval problem \eqref{eq:RPR}.
All experiments are performed in MATLAB R2023b on a 64-bit laptop equipped with an Intel i9-13900HX CPU and 32.0 GB RAM.

\subsection{Example: sparse quantile regression}
Given the response variable $w_{i} \in \mathbb{R}$ and the observed sensing matrix $\Phi=\left(\phi_{1}, \ldots, \phi_{n}\right)^{\top} \in \mathbb{R}^{n \times d}$, we aim to recover a sparse true signal $x \in \mathbb{R}^{d}$ from the regression model
\[
w_{i}=\phi_{i}^{\top} x+z_{i},~i=1, \ldots, n,
\]
where $z_{i} \in \mathbb{R}$ is a noise term. If the noise is heavy-tailed, standard least squares regression may perform poorly; in this case, quantile regression can be preferable because of its robustness \cite{koenker2001quantile,yu2003quantile}. By introducing an auxiliary variable $y=\Phi x$, we can  consider the sparse penalized problem
\begin{equation}\label{eq:SQR}
	\min_{x, y} \frac{1}{n} \sum_{i=1}^{n} \ell_{q}(w_{i}-y_{i})+\tau \sum_{j=1}^{d} p_{c,\delta}(|x_j|),~\text {s.t.}~\Phi x-y=0,
\end{equation}
where the quantile loss is
\[
\ell_{q}(t)=q \max \{t, 0\}+(1-q) \max \{-t, 0\},~q \in(0,1),
\]
and the SCAD regularization $p_{c,\delta}$ is
\[
p_{c,\delta}(|x_j|)= \begin{cases}
	\delta |x_j|,	& |x_j|\leq \delta, \\
	\frac{2c\delta |x_j|-|x_j|^2-\delta^2}{2(c-1)},	& \delta <|x_j| \leq c\delta,\\
	\frac{(c+1)\delta^2}{2},	& |x_j|> c\delta,
\end{cases}
\]
with $c>2$ and $\delta>0$.

Let $f(x)=\tau \sum_{j=1}^{d} p_{c,\delta}(|x_j|)$ and $g(y)=\frac{1}{n} \sum_{i=1}^{n} \ell_{q}(w_{i}-y_{i})$. Since $g$ is Lipschitz continuous with constant $L_g=\frac{1}{n}\max\{q,1-q\}$ and both objectives are lower bounded by $0$, model (\ref{eq:SQR}) satisfies Assumption \ref{ass1}. Thus, Algorithm \ref{alg1} can be used to solve it. We now compute the $x$ and $y$ update steps explicitly. For the $x$ update, the proximal operator of SCAD has a closed form. Taking $\mu_k>\tau/(c-1)$, the minimizer is given by
\[
(x_{k+1})_j=
\left\{\begin{array}{ll}
	(v_k)_j, &\|(v_k)_j\|>c \delta,\\
	{\rm sign}((v_k)_j)  \max \{\|(v_k)_j\|-\frac{\tau \delta}{\mu_k}, 0\}, &\|(v_k)_j\| \leq(1+\frac{\tau}{\mu_k}) \delta, \\
	{\rm sign}((v_k)_j)  \frac{\mu_k(c-1)\|(v_k)_j\|-c \tau \delta}{\mu_k(c-1)-\tau}, &{\rm otherwise},
\end{array}\right.
\]
where $v_k=\bar{x}_k+\frac{\rho_k}{\mu_k} \Phi^{\top}\left(y_k+\frac{\lambda_k}{\rho_k}-\Phi \bar{x}_k\right)$.
Following the implementation in \cite{barber2024convergence}, the $y$ update step separates over the $n$ entries of $y$:
\[
(y_{k+1})_i=
\left\{\begin{array}{ll}
	\tilde{w}_i+\frac{q}{n(\eta_k+\rho_k)}, & w_i-\tilde{w}_i>\frac{q}{n(\eta_k+\rho_k)}, \\
	\tilde{w}_i-\frac{1-q}{n(\eta_k+\rho_k)}, & w_i-\tilde{w}_i<-\frac{1-q}{n(\eta_k+\rho_k)}, \\
	w_{i}, &{\rm otherwise}.
\end{array}\right.
\]
where $u_k=\Phi x_{k+1}-\frac{\lambda_k}{\rho_k}$ and $\tilde{w}_{i}=\frac{\rho_k(u_k)_{i}+\eta_k(\tilde{y}_k)_{i}}{\eta_k+\rho_k}$. 

\begin{figure}[]
	\centering
	\begin{subfigure}{0.32\linewidth}
		\centering
		\includegraphics[width=\linewidth]{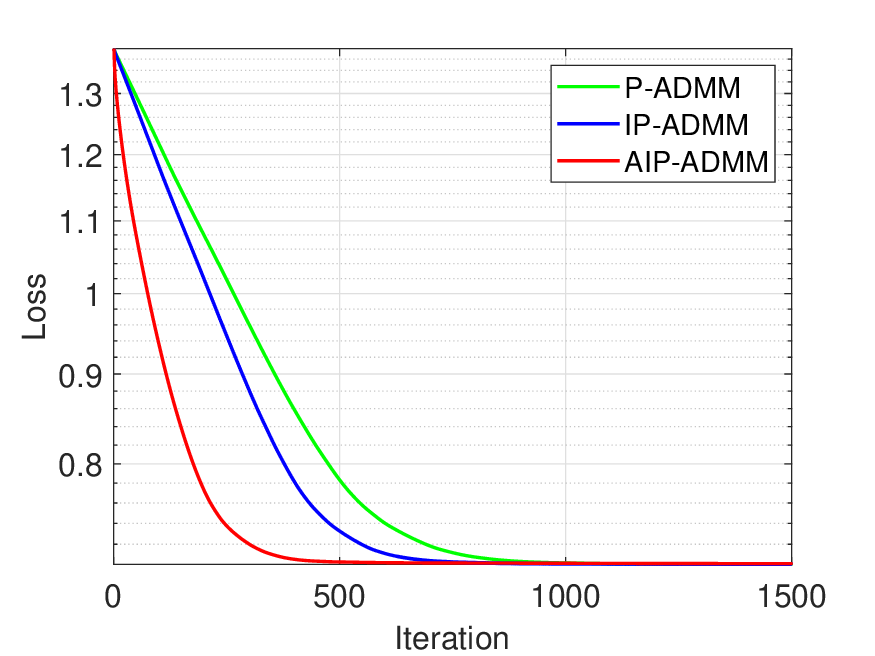}
		\includegraphics[width=\linewidth]{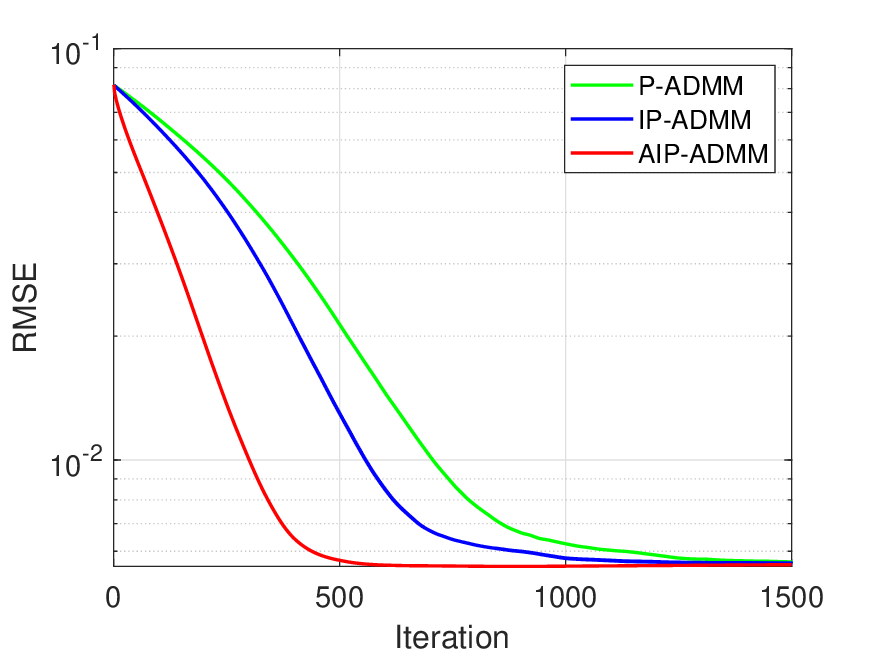}
		\caption{$n=1000,d=1500$}
	\end{subfigure}
	\begin{subfigure}{0.32\linewidth}
		\centering
		\includegraphics[width=\linewidth]{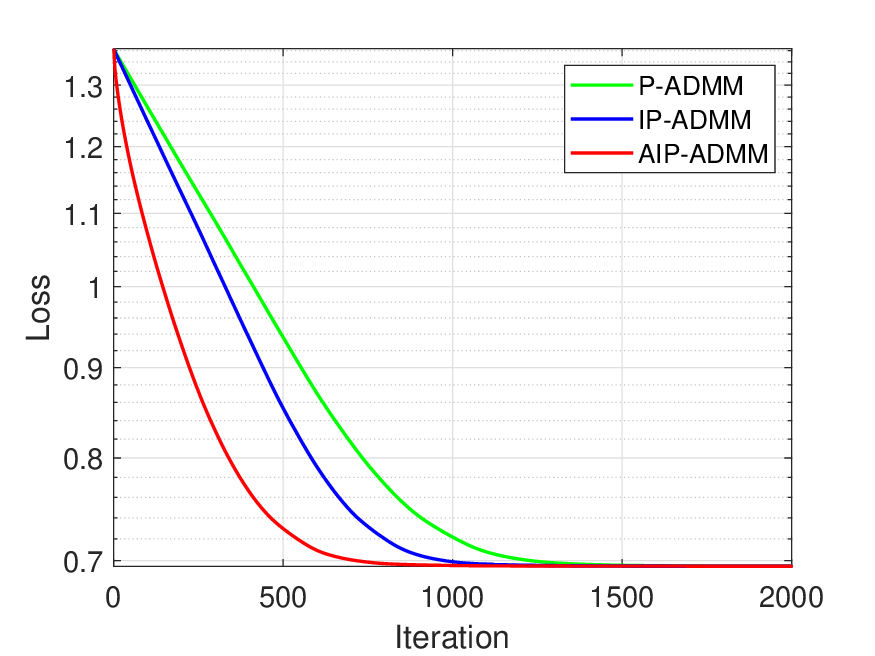}
		\includegraphics[width=\linewidth]{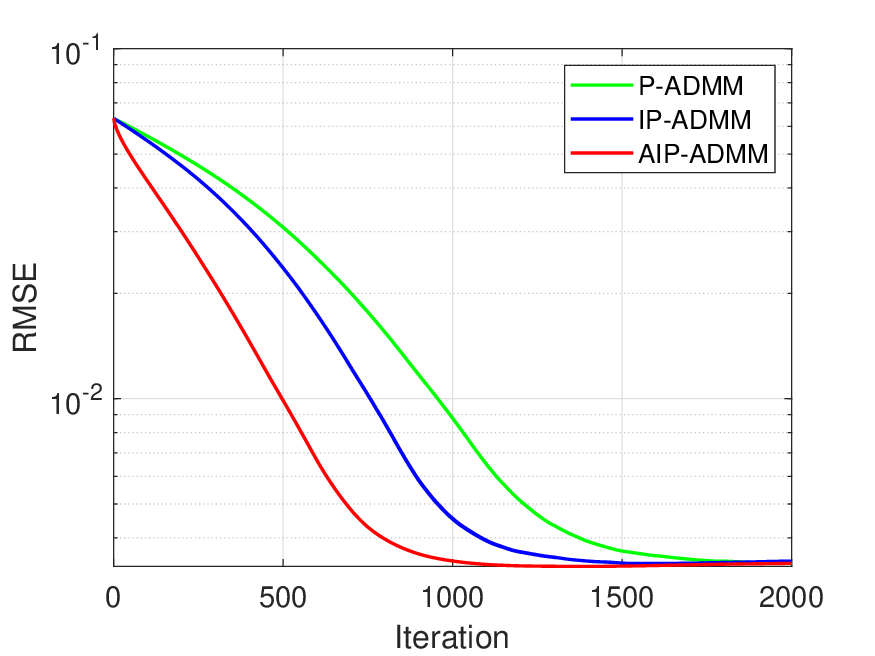}
		\caption{$n=1500,d=2500$}
	\end{subfigure}
	\begin{subfigure}{0.32\linewidth}
		\centering
		\includegraphics[width=\linewidth]{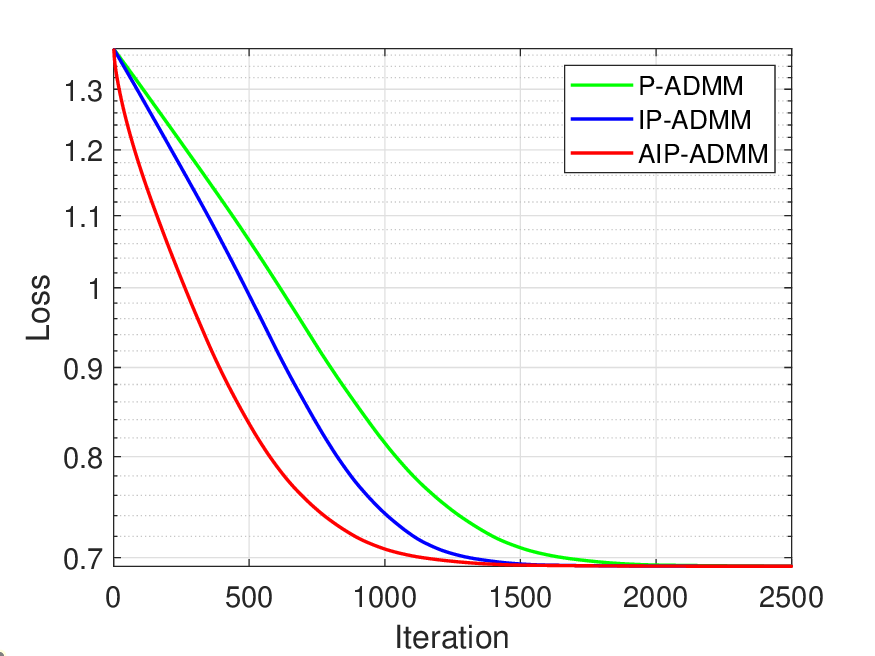}
		\includegraphics[width=\linewidth]{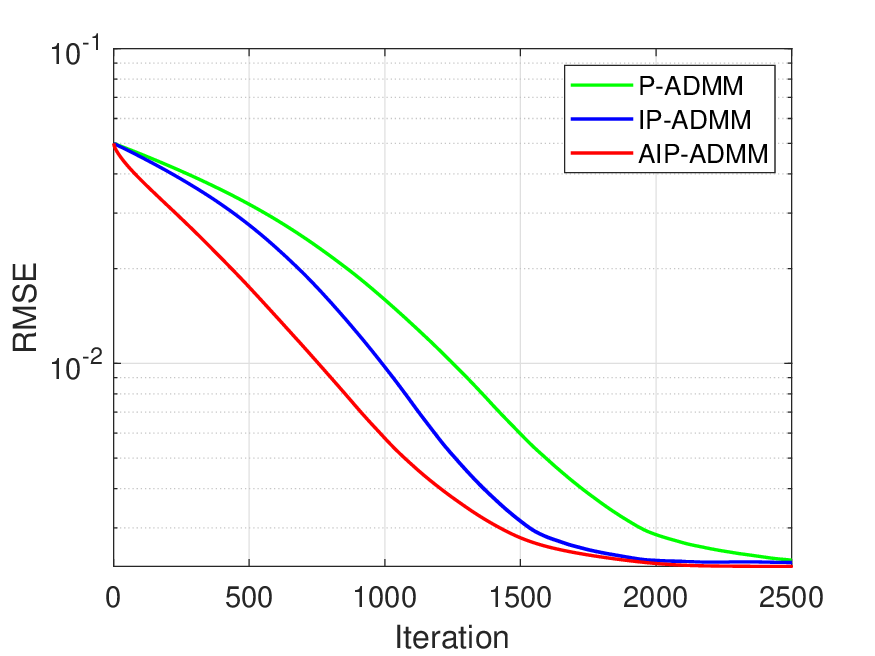}
		\caption{$n=2000,d=4000$}
	\end{subfigure}
	\caption{Performance of P-ADMM, IP-ADMM and AIP-ADMM for solving (\ref{eq:SQR}).}\label{fig:SQR-method}
\end{figure}

\begin{figure}[]
	\centering
	\begin{subfigure}{0.32\linewidth}
		\centering
		\includegraphics[width=\linewidth]{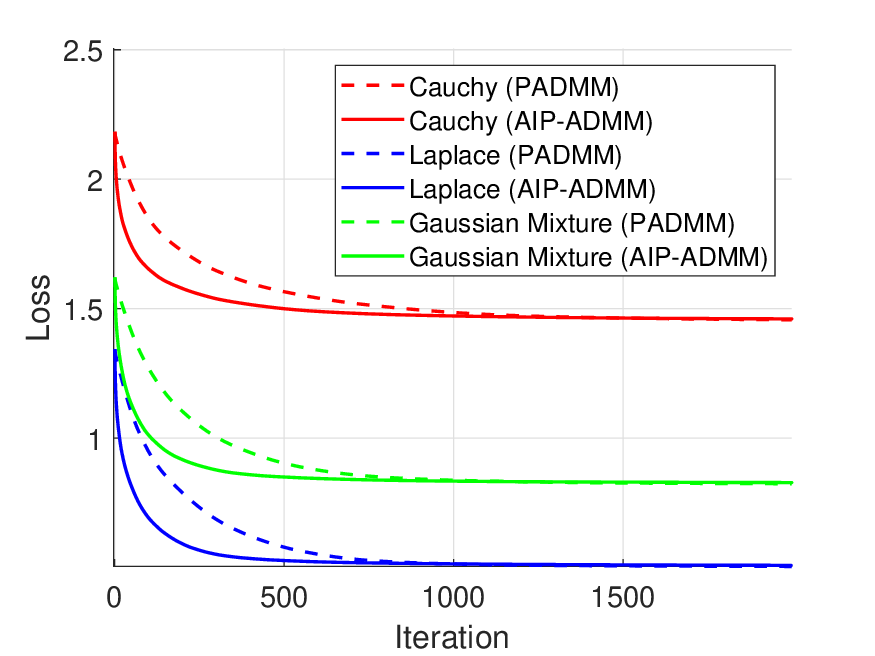}
		\includegraphics[width=\linewidth]{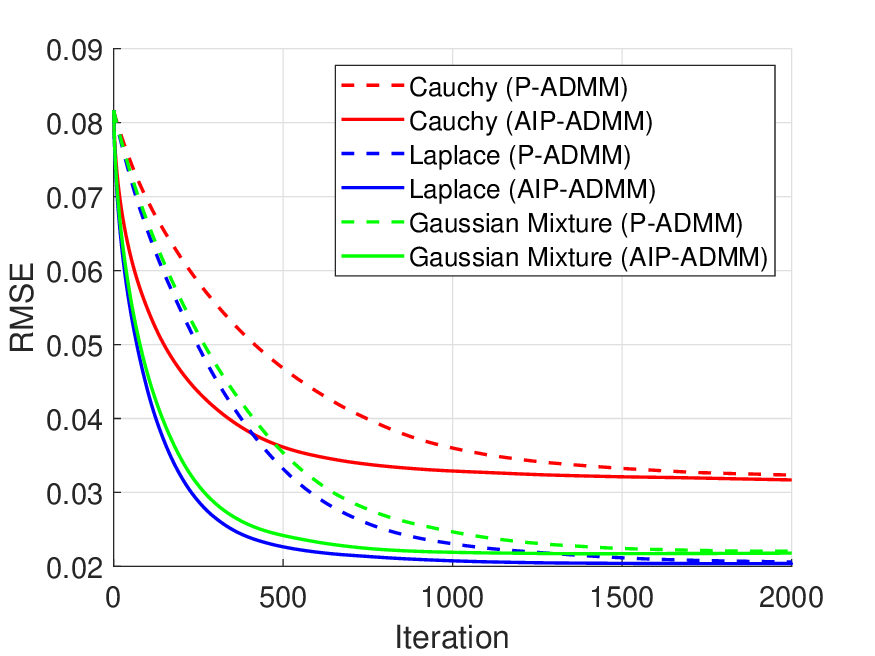}
		\caption{$n=500,d=1500$}
	\end{subfigure}
	\begin{subfigure}{0.32\linewidth}
		\centering
		\includegraphics[width=\linewidth]{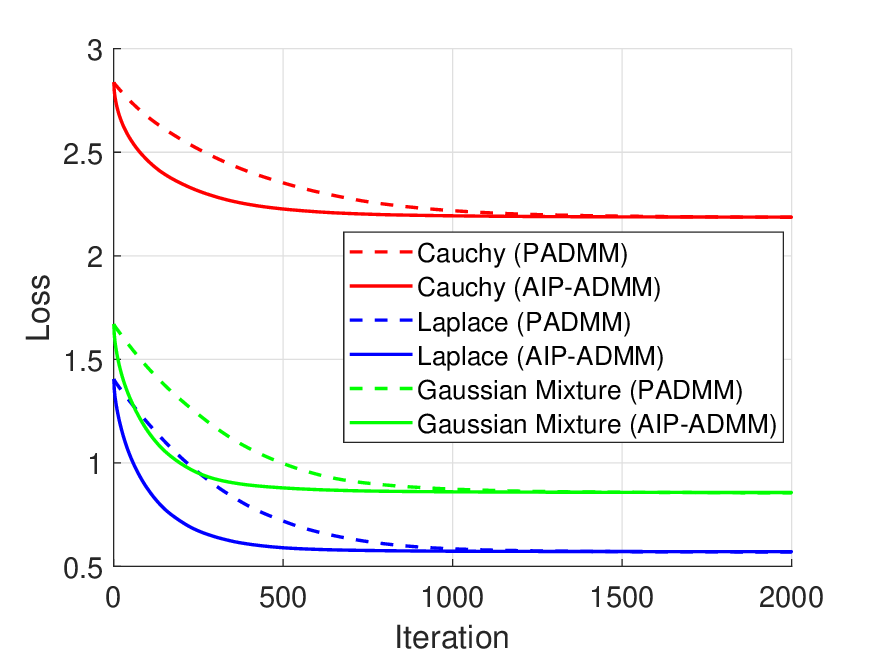}
		\includegraphics[width=\linewidth]{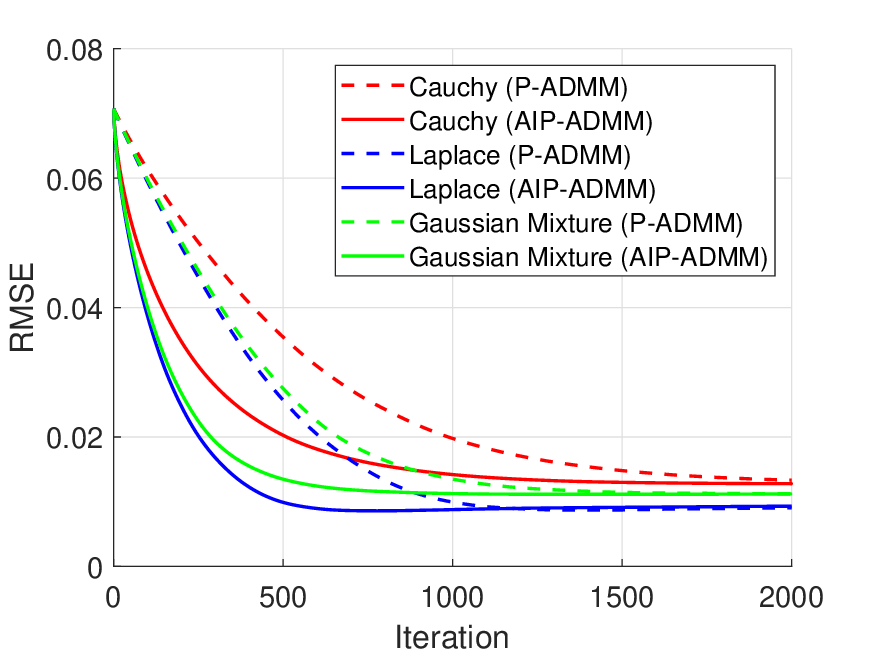}
		\caption{$n=1000,d=2000$}
	\end{subfigure}
	\begin{subfigure}{0.32\linewidth}
		\centering
		\includegraphics[width=\linewidth]{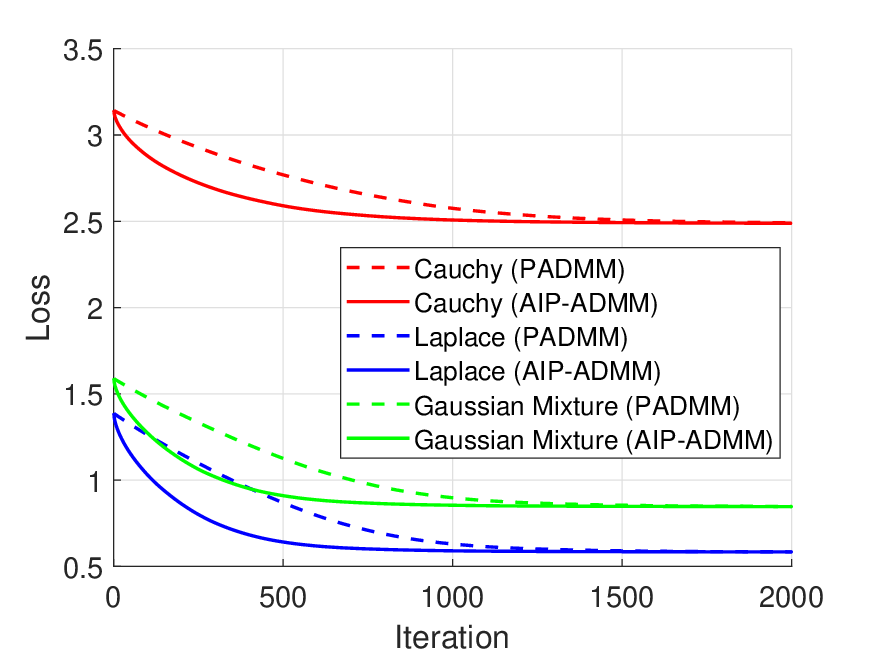}
		\includegraphics[width=\linewidth]{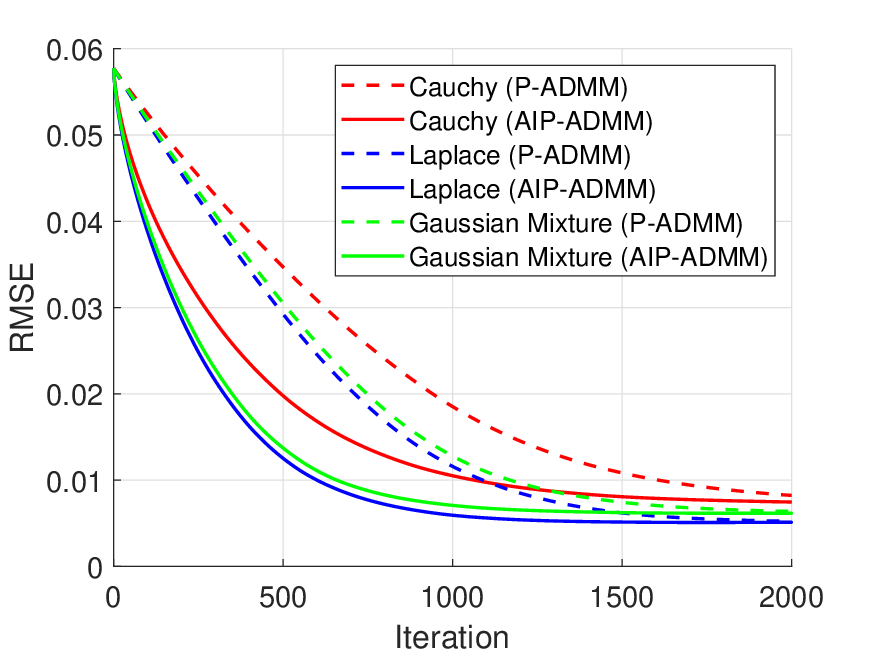}
		\caption{$n=1500,d=3000$}
	\end{subfigure}
	\caption{Performance of P-ADMM (dashed) and AIP-ADMM (solid) for solving (\ref{eq:SQR}) under different noises.}
	\label{fig:SQR-noise}
\end{figure}

We evaluate the empirical performance of AIP-ADMM by comparing it with two baselines: standard proximal ADMM (P-ADMM) and inertial proximal ADMM (IP-ADMM). While all three methods use proximal terms to ensure the subproblems are well-posed, they differ in terms of parameter updating and extrapolation. P-ADMM uses fixed parameters without extrapolation. IP-ADMM introduces extrapolation for both the primal and dual variables while retaining fixed parameters. AIP-ADMM combines symmetric extrapolation with an adaptive penalty parameter update. 
The parameters are set as follows. 
For P-ADMM, we set $\rho_k\equiv 0.01$, $\mu_k=\rho_k \|\Phi^{\top} \Phi\|+10^{-8}$ and $\eta_k=\rho_k +10^{-8}$.  
For IP-ADMM, the additional primal extrapolation parameter is set to $\alpha\equiv 0.25$, and the dual extrapolation uses (\ref{eq:dual-extra}) with $\gamma_k\equiv 0.01$.
For AIP-ADMM, we set $c_\rho=c_\gamma=0.001$, $c_\mu=c_\rho \|\Phi^{\top} \Phi\|+10^{-8}$, $c_\eta=c_\rho +10^{-8}$, $c_\alpha = \frac{c_\mu-c_\rho\sigma_{\max}(\Phi^{\top} \Phi)}{4(c_\mu-c_\rho\sigma_{\min}(\Phi^{\top} \Phi))}$ and $\Lambda=\inf$.  
The parameters for model (\ref{eq:SQR}) are set as $q=0.5$, $c=4$, $\delta=0.3$ and $\tau=0.1$. 
The matrix $\Phi\in\mathbb{R}^{n\times d}$ is constructed with i.i.d. $\mathcal{N}(0, 1)$ entries. We define $w_{i}=\phi_{i}^{\top} \tilde{x}+z_{i}$, where $\phi_i$ is the $i$-th row of $\Phi$ and the true signal is $\tilde{x} = (1,\dots, 1, 0,\dots, 0)$ with 10 nonzero entries. The noise terms $z_i$ are drawn i.i.d. from a standard $t$ distribution with 5 degrees of freedom. All algorithms use the same initialization $(x_1,y_1,\lambda_1)=(0, 0, 0)$.

Fig. \ref{fig:SQR-method} shows the objective function value (Loss) and the root-mean-square error (RMSE) versus the number of iterations. Across all tested problem sizes, IP-ADMM decreases both the objective value and the RMSE faster than P-ADMM. AIP-ADMM requires considerably fewer iterations than IP-ADMM, demonstrating the effectiveness of the adaptive strategy. The RMSE curves support this finding and demonstrate that AIP-ADMM rapidly minimizes estimation error to the level of statistical noise.

To examine the robustness of the proposed algorithm in statistically challenging environments, we conduct experiments under three heavy-tailed noise models: Laplace noise, which has exponential tails; Gaussian mixture noise, in which 10\% of the samples are outliers with increased variance; and Cauchy noise, the most extreme heavy-tailed case, as its mean and variance are undefined. In this test, the model parameters are set to $c=5$ and $\delta=0.2$. 
Fig. \ref{fig:SQR-noise} shows that AIP-ADMM decreases both the objective function and the RMSE faster than P-ADMM across all tested noise models and problem dimensions. The combination of symmetric extrapolation and adaptive parameter updates enables AIP-ADMM to move through poorly conditioned regions of the objective function more effectively. The gap remains visible at larger scales, indicating that the acceleration does not degrade as the problem size increases. The Cauchy distribution has no finite variance, and extreme outliers occur frequently. These outliers substantially perturb the empirical quantile loss and make the optimization landscape rugged. Under Cauchy noise, the performance gap between P-ADMM and AIP-ADMM is largest. When extreme outliers dominate the gradient information, the fixed penalty parameter in P-ADMM struggles to balance the primal and dual residuals. In contrast, AIP-ADMM's adaptive update adjusts the penalty and step size, preventing the algorithm from stalling due to residual imbalance.
	
\subsection{Application: phase retrieval}
In this subsection, we apply the proposed method to the phase retrieval problem (\ref{eq:RPR}) with Fourier phaseless measurements and MCP regularization to improve the quality of image reconstruction. Given the Fourier magnitude $b \in \mathbb{R}^{m}$ of an unknown signal, we solve the following minimization problem:
\[
\min_x \frac{1}{2 m}\||\mathcal{F} x|-b\|^{2}+P_{c,\delta}(x),
\]
where $\mathcal{F}:\mathbb{R}^{n}\to\mathbb{C}^m$ is the Fourier transform operator, $(\mathcal{F} x)_k=\sum_{i=0}^{n-1}(x)_i e^{-j\frac{2\pi i k}{m}}$ for $k=0,1,\dots,m-1$, $(\cdot)_k$ denotes the $(k+1)$-th component of a vector, and $j^2=-1$.
The MCP regularization is defined by
\[
P_{c,\delta}(y)= \begin{cases}
	\delta |y|-\frac{y^2}{2c},	& |y|\leq c\delta, \\
	\frac{c \delta^2}{2},	& |y|> c\delta,
\end{cases}
\]
where $\delta>0$ and $c>1$. By introducing an auxiliary variable $y=x$, we obtain the separable reformulation
\begin{equation}\label{eq:FPR}
	\min_{x,y} \frac{1}{2 m}\||\mathcal{F} x|-b\|^{2}+P_{c,\delta}(y), \text { s.t. } x-y=0.
\end{equation}
Define $f(x)= \frac{1}{2 m}\||\mathcal{F} x|-b\|^{2}$ and  $g(y)=P_{c,\delta}(y)$. The function $g$ is Lipschitz continuous with constant $L_g=\delta$, and both objectives are lower bounded by 0. Therefore, model (\ref{eq:FPR}) satisfies Assumption \ref{ass1}. 
For variable updates, the $x$-update is computed using the method in \cite{ma2024untrained,chang2019blind}. 
Applying the proximity operator of MCP and setting $t_k:=\frac{1}{\eta_k+\rho_k}<c$, the $y$-update separates into the $n$ entries of $y$:
\[
(y_{k+1})_j=
\left\{\begin{array}{ll}
	0, &|(v_k)_j|\leq  \delta t_k, \\
	{\rm sign}\big((v_k)_j\big) \frac{|(v_k)_j|-\delta t_k}{1-t_k/c},~&\delta t_k\leq|(v_k)_j|\leq c \delta, \\
	(v_k)_j, &|(v_k)_j|\geq c \delta,
\end{array}\right.
\]
where $v_k= t_k\big(\rho_kx_{k+1}-\lambda_k+\eta_k\bar{y}_k\big)$.

We compare AIP-ADMM with TRAD (without the network) from \cite{ma2024untrained} and PADM from \cite{mirzaeifard2022robust}. The performance of the three  algorithms is evaluated by the peak signal-to-noise ratio (PSNR) and structural similarity (SSIM) of the reconstructed images. The dataset contains natural images of people and objects. The sampling ratio $r$ denotes the ratio of the measurement length to the image length in each dimension. For 2D images with equal width and height, $r=\sqrt{m}/\sqrt{n}$. We focus on cases with few measurements ($r<2$), which are severely ill-posed and for which the uniqueness of the solution has not been theoretically established. All methods terminate after 1000 iterations. The parameters are set to $\rho=1$ for TRAD, $\rho_u=\rho_h=1$ and $\eta=1.99$ for PADM, and $c_\gamma=c_\rho=1$, $c_\mu=c_\eta=1.1$ and $c_\alpha=\frac{1}{4}$ for AIP-ADMM.

\begin{table}[]
	\caption{The PSNR (dB)/SSIM of the reconstructed results by different algorithms.}
	\label{tab:FPR}
	\begin{tabular}[\columnwidth]{ccccc}
		\toprule
		Image & Barbara & Bridge & Cameraman & House   \\
		\midrule
		TRAD & 18.77/0.71 & 39.21/0.98 & 22.76/0.53 & 38.12/0.95   \\
		PADM & 18.08/0.65 & 31.10/0.93 & 22.13/0.50 & 33.60/0.89   \\
		AIP-ADMM & 46.70/0.99 & 43.24/0.99 & 26.33/0.67 & 39.73/0.96 \\
		\bottomrule
	\end{tabular}
\end{table}

\begin{figure}[]
		\centering
		\begin{subfigure}{.24\linewidth}
			\centering
			\includegraphics[width=\linewidth]{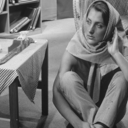}
			\includegraphics[width=\linewidth]{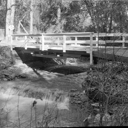}
			\includegraphics[width=\linewidth]{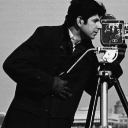}
			\includegraphics[width=\linewidth]{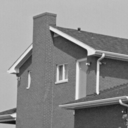}
			\caption{Ground truth}
		\end{subfigure}
		\begin{subfigure}{.24\linewidth}
			\centering
			\includegraphics[width=\linewidth]{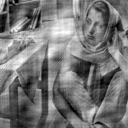}
			\includegraphics[width=\linewidth]{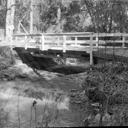}
			\includegraphics[width=\linewidth]{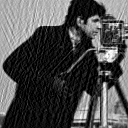}
			\includegraphics[width=\linewidth]{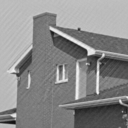}
			\caption{TRAD}
		\end{subfigure}
		\begin{subfigure}{.24\linewidth}
			\centering
			\includegraphics[width=\linewidth]{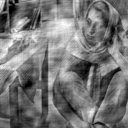}
			\includegraphics[width=\linewidth]{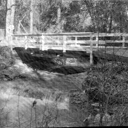}
			\includegraphics[width=\linewidth]{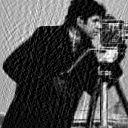}
			\includegraphics[width=\linewidth]{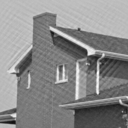}
			\caption{PADM}
		\end{subfigure}
		\begin{subfigure}{.24\linewidth}
			\centering
			\includegraphics[width=\linewidth]{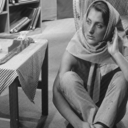}
			\includegraphics[width=\linewidth]{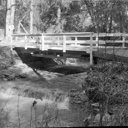}
			\includegraphics[width=\linewidth]{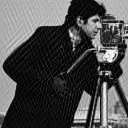}
			\includegraphics[width=\linewidth]{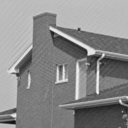}
			\caption{AIP-ADMM}
		\end{subfigure}
		\caption{Performance of the methods for solving \eqref{eq:FPR}. From top to bottom: Barbara, Bridge, Cameraman and House. From left to right: the ground truth and the restored images by TRAD, PADM and AIP-ADMM, respectively.}\label{fig:FPR}
	\end{figure}

The parameters for the model (\ref{eq:FPR}) are set to $r=1.9$, $\delta=0.01$, $c=3.7$ and $\varepsilon=0.001$ in this test. Table \ref{tab:FPR} and Fig. \ref{fig:FPR} show the reconstruction quality of TRAD, PADM and AIP-ADMM under noiseless settings. AIP-ADMM achieves the highest PSNR and SSIM values on all four test images. This improvement is particularly evident in the Barbara and Bridge images, which have rich textures and complex structures. TRAD and PADM produce reasonable reconstructions, but their accuracy is visibly lower. These results suggest that AIP-ADMM's inertial acceleration and adaptive scheme lead to a more effective exploration of the nonconvex landscape, yielding higher-quality solutions with fewer measurements.

\begin{table}[h]
	\caption{The PSNR (dB)/SSIM of the results reconstructed by different algorithms at various noise levels. A low SNR indicates a high level of noise.}
	\label{tab:FPR-noise}
	\begin{tabular}[\columnwidth]{ccccccc}
		\toprule
		Noise & \multicolumn{2}{c}{SNR=50 dB} & \multicolumn{2}{c}{SNR=40 dB} & \multicolumn{2}{c}{SNR=30 dB} \\
		Image & Barbara & Bridge  & Barbara & Bridge & Barbara & Bridge  \\
		\midrule
		TRAD & 31.81/0.9255 & 25.84/0.81 & 28.20/0.85 & 22.70/0.66  & 23.34/0.67 & 20.59/0.53\\
		PADM & 32.65/0.9352 & 23.11/0.71 & 25.26/0.66 & 22.54/0.66 & 16.09/0.36 & 20.60/0.53\\
		AIP-ADMM & 34.68/0.9557 & 34.68/0.95 & 29.16/0.86 & 27.80/0.86 & 24.14/0.69 & 22.68/0.64\\
		\bottomrule
	\end{tabular}
\end{table}

We further examine the behavior of the three algorithms under measurement noise. A noisy measurement is defined as  $b=|\mathcal{F}x|+\mathcal{N}$, where the Gaussian noise $\mathcal{N}$ has a zero mean and a standard deviation $\sigma$. The noise level is represented by the signal-to-noise ratio (SNR), which is defined as ${\rm SNR}=20\log_{10}\big({\rm Var}(|\mathcal{F}x|)/\sigma^2\big)$, where ${\rm Var}(|\mathcal{F}x|)$ is the variance of $|\mathcal{F}x|$. For this test, we set the parameters for model (\ref{eq:FPR}) as $r=1.8$, $\delta=0.1$, $c=5$ and $\varepsilon=0.01$. Table \ref{tab:FPR-noise} shows the results under measurement noise at different SNRs. AIP-ADMM achieves the highest PSNR and SSIM consistently at all noise levels and degrades the least as the SNR decreases. In contrast, PADM deteriorates sharply at low SNRs, suggesting that the auxiliary-variable update in PADM is sensitive to noise perturbations in high-dimensional image settings. TRAD remains relatively stable across noise levels but is outperformed by AIP-ADMM. The advantage of AIP-ADMM can be attributed to its inertial mechanism, which accelerates escape from flat or ill-conditioned regions of the objective. Additionally, its adaptive parameter updates maintain good conditioning of the subproblems throughout the iterations and prevent oscillation caused by parameter mismatch.

	\section{Concluding remarks}\label{sec5}
	This paper studies the convergence of an inertial proximal ADMM for nonconvex composite optimization. We propose the AIP-ADMM algorithm, which uses inertial extrapolation for the primal and dual variables and takes advantage of the symmetry between the two updates in saddle-point formulations. The AIP-ADMM algorithm incorporates a discounted multiplier update, projections, and an adaptive momentum mechanism for the dual variable. The nonexpansiveness of the Euclidean projection enables us to control the dual difference under minimal continuity assumptions, thereby avoiding smoothness requirements on the objective function. We demonstrate that the AIP-ADMM algorithm achieves an $\epsilon$-stationary solution in $\mathcal{O}(\epsilon^{-3})$ iterations. Numerical results on sparse quantile regression and phase retrieval confirm the effectiveness of the AIP-ADMM algorithm.

	\bibliography{references}

@article{hien2024inertial,
	title={An inertial {ADMM} for a class of nonconvex composite optimization with nonlinear coupling constraints},
	author={Hien, Le Thi Khanh and Papadimitriou, Dimitri},
	journal={Journal of Global Optimization},
	volume={89},
	number={4},
	pages={927--948},
	year={2024},
	publisher={Springer}
}

@article{hien2022inertial,
	title={Inertial alternating direction method of multipliers for non-convex non-smooth optimization},
	author={Hien, Le Thi Khanh and Phan, Duy Nhat and Gillis, Nicolas},
	journal={Computational Optimization and Applications},
	volume={83},
	number={1},
	pages={247--285},
	year={2022},
	publisher={Springer}
}

@article{barber2024convergence,
	title={Convergence for nonconvex {ADMM}, with applications to {CT} imaging},
	author={Barber, Rina Foygel and Sidky, Emil Y},
	journal={Journal of Machine Learning Research},
	volume={25},
	number={38},
	pages={1--46},
	year={2024}
}

@article{zhou2026perturbed,
	title={Perturbed Proximal Gradient {ADMM} for Nonconvex Composite Optimization}, 
	author={Zhou, Yuan and Shi, Xinli and Guo, Luyao and Cao, Jinde and Abdel-Aty, Mahmoud},
	journal={IEEE Transactions on Automatic Control}, 
	year={2026},
	volume={71},
	number={11},
	pages={7521-7528}
}

@article{dang2025multi,
	title={Multi-block relaxed-dual linear inertial {ADMM} algorithm for nonconvex and nonsmooth problems with nonseparable structures},
	author={Dang, Yazheng and Chen, Liyuan and Gao, Yan},
	journal={Numerical Algorithms},
	volume={98},
	number={1},
	pages={251--285},
	year={2025},
	publisher={Springer}
}

@article{sun2019inertial,
	title={Inertial nonconvex alternating minimizations for the image deblurring},
	author={Sun, Tao and Barrio, Roberto and Rodr{\'\i}guez, Marcos and Jiang, Hao},
	journal={IEEE Transactions on Image Processing},
	volume={28},
	number={12},
	pages={6211--6224},
	year={2019},
	publisher={IEEE}
}

@article{chen2015inertial,
	title={Inertial proximal {ADMM} for linearly constrained separable convex optimization},
	author={Chen, Caihua and Chan, Raymond H and Ma, Shiqian and Yang, Junfeng},
	journal={SIAM Journal on Imaging Sciences},
	volume={8},
	number={4},
	pages={2239--2267},
	year={2015},
	publisher={SIAM}
}

@article{wang2026inertial,
	title={A $\theta$-inertial {ADMM} for efficient and stable nonconvex optimization},
	author={Wang, Xiaoquan  and Zhu, Jiaqi  and Shao, Hu },
	journal={Journal of Computational and Applied Mathematics},
	volume={483},
	pages={117420},
	year={2026},
}

@article{huynh2026heavy,
	title={Heavy-ball momentum for dual updates in {ADMM}: {A}lgorithm design and convergence analysis},
	author={Huynh, Duc Quoc and Hwang, Feng-Nan},
	journal={Numerical Algorithms},
	doi={10.1007/s11075-026-02471-z},
	year={2026},
	publisher={Springer}
}

@article{li2025riemannian,
	title={A {R}iemannian alternating direction method of multipliers},
	author={Li, Jiaxiang and Ma, Shiqian and Srivastava, Tejes},
	journal={Mathematics of Operations Research},
	volume={50},
	number={4},
	pages={3222--3242},
	year={2025},
	publisher={INFORMS}
}

@inproceedings{yuan2025admm,
	title={{ADMM} for nonconvex optimization under minimal continuity assumption},
author={Yuan, Ganzhao},
booktitle={International Conference on Learning Representations},
volume={2025},
pages={44235--44277},
year={2025}
}

@article{ma2024untrained,
	title={Untrained neural network embedded {F}ourier phase retrieval from few measurements},
	author={Ma, Liyuan and Wang, Hongxia and Leng, Ningyi  and Yuan, Ziyang },
	journal={Signal Processing},
	volume={219},
	pages={109396},
	year={2024}
}

@article{chang2019blind,
	title={Blind ptychographic phase retrieval via convergent alternating direction method of multipliers},
	author={Chang, Huibin and Enfedaque, Pablo and Marchesin, Stefano},
	journal={SIAM Journal on Imaging Sciences},
	volume={12},
	number={1},
	pages={153-185},
	year={2019},
}

@article{polyak1964some,
	title={Some methods of speeding up the convergence of iteration methods},
	author={Polyak, Boris T},
	journal={USSR Computational Mathematics and Mathematical Physics},
	volume={4},
	number={5},
	pages={1--17},
	year={1964},
	publisher={Elsevier}
}

@article{boyd2011distributed,
	title={Distributed optimization and statistical learning via the alternating direction method of multipliers},
	author={Boyd, Stephen and Parikh, Neal and Chu, Eric and Peleato, Borja and Eckstein, Jonathan},
	journal={Foundations and Trends{\textregistered} in Machine learning},
	volume={3},
	number={1},
	pages={1--122},
	year={2011},
	publisher={Emerald Publishing Limited}
}

@article{bai2025inexact,
	title={An inexact {ADMM} for separable nonconvex and nonsmooth optimization},
author={Bai, Jianchao and Zhang, Miao and Zhang, Hongchao},
journal={Computational Optimization and Applications},
volume={90},
number={2},
pages={445--479},
year={2025},
publisher={Springer}
}

@inproceedings{Mirzaeifard2025Smoothing,
	title={Smoothing {ADMM} for Non-Convex and Non-Smooth Hierarchical Federated Learning},
	author={Mirzaeifard, Reza and Werner, Stefan},
	booktitle={2025 33rd European Signal Processing Conference (EUSIPCO)},
	pages={1178--1182},
	year={2025},
	organization={IEEE}
}

@article{Li2015GLOBAL,
	title={Global convergence of splitting methods for nonconvex composite optimization},
	author={Li, Guoyin and Pong, Ting Kei},
	journal={SIAM Journal on Optimization},
	volume={25},
	number={4},
	pages={2434--2460},
	year={2015},
	publisher={SIAM}
}

@article{Bot2020proximal,
	title={The proximal alternating direction method of multipliers in the nonconvex setting: {C}onvergence analysis and rates},
	author={Bo{\c{t}}, Radu Ioan and Nguyen, Dang-Khoa},
	journal={Mathematics of Operations Research},
	volume={45},
	number={2},
	pages={682--712},
	year={2020},
	publisher={INFORMS}
}

@article{Chen2021On,
	title={On the equivalence of inexact proximal {ALM} and {ADMM} for a class of convex composite programming},
	author={Chen, Liang and Li, Xudong and Sun, Defeng and Toh, Kim-Chuan},
	journal={Mathematical Programming},
	volume={185},
	number={1},
	pages={111--161},
	year={2021},
	publisher={Springer}
}

@article{bolte2014proximal,
	title={Proximal alternating linearized minimization for nonconvex and nonsmooth problems},
	author={Bolte, J{\'e}r{\^o}me and Sabach, Shoham and Teboulle, Marc},
	journal={Mathematical Programming},
	volume={146},
	number={1},
	pages={459--494},
	year={2014},
	publisher={Springer}
}

@article{he20121,
	title={On the ${O}(1/n)$ convergence rate of the {D}ouglas--{R}achford alternating direction method},
	author={He, Bingsheng and Yuan, Xiaoming},
	journal={SIAM Journal on Numerical Analysis},
	volume={50},
	number={2},
	pages={700--709},
	year={2012},
	publisher={SIAM}
}

@article{sun2025accelerating,
	title={Accelerating preconditioned {ADMM} via degenerate proximal point mappings},
	author={Sun, Defeng and Yuan, Yancheng and Zhang, Guojun and Zhao, Xinyuan},
	journal={SIAM Journal on Optimization},
	volume={35},
	number={2},
	pages={1165--1193},
	year={2025},
	publisher={SIAM}
}

@article{attouch2013convergence,
	title={Convergence of descent methods for semi-algebraic and tame problems: proximal algorithms, forward--backward splitting, and regularized {G}auss--{S}eidel methods},
	author={Attouch, Hedy and Bolte, J{\'e}r{\^o}me and Svaiter, Benar Fux},
	journal={Mathematical Programming},
	volume={137},
	number={1},
	pages={91--129},
	year={2013},
	publisher={Springer}
}

@article{zhang2010nearly,
	title={Nearly unbiased variable selection under minimax concave penalty},
	author={Zhang, Cunhui},
	journal={The Annals of Statistics},
	volume={38},
	number={2},
	pages={894--942},
	year={2010}
}

@article{fan2001variable,
	title={Variable selection via nonconcave penalized likelihood and its oracle properties},
	author={Fan, Jianqing and Li, Runze},
	journal={Journal of the American Statistical Association},
	volume={96},
	number={456},
	pages={1348--1360},
	year={2001},
	publisher={Taylor \& Francis}
}

@article{jaganathan2016phase,
	title={Phase retrieval: {A}n overview of recent developments},
	author={Jaganathan, Kishore and Eldar, Yonina C and Hassibi, Babak},
	journal={Optical Compressive Imaging},
	pages={279--312},
	year={2016},
	publisher={CRC Press}
}

@article{fannjiang2020numerics,
	title={The numerics of phase retrieval},
	author={Fannjiang, Albert and Strohmer, Thomas},
	journal={Acta Numerica},
	volume={29},
	pages={125--228},
	year={2020},
	publisher={Cambridge University Press}
}

@article{miao1999extending,
	title={Extending the methodology of {X}-ray crystallography to allow imaging of micrometre-sized non-crystalline specimens},
	author={Miao, Jianwei and Charalambous, Pambos and Kirz, Janos and Sayre, David},
	journal={Nature},
	volume={400},
	number={6742},
	pages={342--344},
	year={1999},
	publisher={Nature Publishing Group UK, London}
}

@inproceedings{kech2015quantum,
	title={From quantum tomography to phase retrieval and back},
	author={Kech, Michael and Wolf, Michael M.},
	booktitle={International Conference on Sampling Theory and Applications},
	volume={94},
	pages={173--177},
	year={2015}
}

@article{shechtman2015phase,
	title={Phase retrieval with application to optical imaging: a contemporary overview},
	author={Shechtman, Yoav and Eldar, Yonina C and Cohen, Oren and Chapman, Henry Nicholas and Miao, Jianwei and Segev, Mordechai},
	journal={IEEE signal processing magazine},
	volume={32},
	number={3},
	pages={87--109},
	year={2015},
	publisher={IEEE}
}

@inproceedings{mirzaeifard2022robust,
	title={Robust phase retrieval with non-convex penalties},
	author={Mirzaeifard, Reza and Venkategowda, Naveen KD and Werner, Stefan},
	booktitle={2022 56th Asilomar Conference on Signals, Systems, and Computers},
	pages={1291--1295},
	year={2022},
	organization={IEEE}
}

@article{koenker2001quantile,
	title={Quantile regression},
	author={Koenker, Roger and Hallock, Kevin F},
	journal={Journal of Economic Perspectives},
	volume={15},
	number={4},
	pages={143--156},
	year={2001},
	publisher={American Economic Association}
}

@article{yu2003quantile,
	title={Quantile regression: applications and current research areas},
	author={Yu, Keming and Lu, Zudi and Stander, Julian},
	journal={Journal of the Royal Statistical Society Series D: The Statistician},
	volume={52},
	number={3},
	pages={331--350},
	year={2003},
	publisher={Oxford University Press}
}

@article{liu2023entropy,
	title={An entropy-regularized {ADMM} for binary quadratic programming},
	author={Liu, Haoming and Deng, Kangkang and Liu, Haoyang and Wen, Zaiwen},
	journal={Journal of Global Optimization},
	volume={87},
	number={2},
	pages={447--479},
	year={2023},
	publisher={Springer}
}

@article{wen2012alternating,
	title={Alternating direction methods for classical and ptychographic phase retrieval},
	author={Wen, Zaiwen and Yang, Chao and Liu, Xin and Marchesini, Stefano},
	journal={Inverse Problems},
	volume={28},
	number={11},
	pages={115010},
	year={2012},
	publisher={IOP Publishing}
}

@book{rockafellar1998variational,
	title={Variational Analysis},
	author={Rockafellar, R Tyrrell and Wets, Roger JB},
	year={1998},
	publisher={Springer}
}

@article{yang2022proximal,
	title={Proximal {ADMM} for nonconvex and nonsmooth optimization},
	author={Yang, Yu and Jia, Qing-Shan and Xu, Zhanbo and Guan, Xiaohong and Spanos, Costas J},
	journal={Automatica},
	volume={146},
	pages={110551},
	year={2022},
	publisher={Elsevier}
}

@article{o2015adaptive,
	title={Adaptive restart for accelerated gradient schemes},
	author={O’donoghue, Brendan and Candes, Emmanuel},
	journal={Foundations of Computational Mathematics},
	volume={15},
	number={3},
	pages={715--732},
	year={2015},
	publisher={Springer}
}

@article{hadjisavvas2026heavy,
	title={Heavy ball and {N}esterov accelerations with {H}essian-driven damping for nonconvex optimization},
	author={Hadjisavvas, N and Lara, F and Marcavillaca, RT and Vuong, PT},
	journal={Applied Mathematics \& Optimization},
	volume={93},
	number={3},
	pages={63},
	year={2026},
	publisher={Springer}
}

@article{lessard2016analysis,
	title={Analysis and design of optimization algorithms via integral quadratic constraints},
	author={Lessard, Laurent and Recht, Benjamin and Packard, Andrew},
	journal={SIAM Journal on Optimization},
	volume={26},
	number={1},
	pages={57--95},
	year={2016},
	publisher={SIAM}
}

@article{attouch2010proximal,
	title={Proximal alternating minimization and projection methods for nonconvex problems: An approach based on the {K}urdyka-{\L}ojasiewicz inequality},
	author={Attouch, H{\'e}dy and Bolte, J{\'e}r{\^o}me and Redont, Patrick and Soubeyran, Antoine},
	journal={Mathematics of Operations Research},
	volume={35},
	number={2},
	pages={438--457},
	year={2010},
	publisher={INFORMS}
}

@article{hare2009computing,
	title={Computing proximal points of nonconvex functions},
	author={Hare, Warren and Sagastiz{\'a}bal, Claudia},
	journal={Mathematical Programming},
	volume={116},
	number={1},
	pages={221--258},
	year={2009},
	publisher={Springer}
}

@article{hou2026efficient,
	title={On the efficient computation of proximal operators of affine-constrained nonconvex functions},
	author={Hou, Di and Tang, Tianyun and Toh, Kim-Chuan and Wang, Shiwei},
	journal={Mathematics of Operations Research},
	year={2026},
	publisher={INFORMS}
}
	
\end{document}